\documentclass[11pt]{article}

\usepackage{graphicx} % Required for inserting images
\usepackage[T1]{fontenc}
\usepackage{anyfontsize}
\usepackage{pgf}
\usepackage{wrapfig}
\usepackage[margin=1.0in]{geometry}
\usepackage{amsfonts}
\usepackage{amsmath}
\usepackage{amssymb}
\usepackage{mathabx}
\usepackage{xcolor}
\usepackage{caption}
\usepackage{algorithm}
\usepackage{algpseudocode}
\usepackage{comment}
\usepackage{authblk}
\usepackage{hyperref}
\usepackage{subcaption}
\usepackage[most]{tcolorbox}
\usepackage{amsthm}
\usepackage{bm}
\usepackage[eulergreek]{sansmath}
\usepackage[pagewise]{lineno}

\definecolor{boxblue}{RGB}{238,247,255}
\tcbset{
  enhanced,
  breakable,
  frame hidden,
  boxrule=0pt,
  colback=boxblue,
  sharp corners,
  left=1.0em,
  right=1.0em,
  top=0.8em,
  bottom=0.8em,
}

\theoremstyle{plain}
\newtheorem{theorem}{Theorem}[section]
\newtheorem{defn}[theorem]{Definition}
\newtheorem{prop}[theorem]{Proposition}
\newtheorem{lemma}[theorem]{Lemma}

\theoremstyle{remark}
\newtheorem{remark}[theorem]{Remark}
\newtheorem{example}[theorem]{Example}

\counterwithin{equation}{section}

\newcommand{\sym}{\mathbf{S}^d}
\newcommand{\symp}{\mathbf{S}_+^d}
\newcommand{\spd}{\mathbf{S}^d_{++}}

\newcommand{\id}{\mathrm{Id}}

\newcommand{\diff}{\mathrm{d}}

\newcommand{\R}{\mathbb{R}}
\newcommand{\E}{\mathbb{E}}

\newcommand{\KL}{\operatorname{KL}}
\newcommand{\OT}{\operatorname{OT}}

\newcommand{\tr}{\operatorname{tr}}
\renewcommand{\hat}{\widehat}

\newcommand{\hess}{\mathrm{Hess}}
\newcommand{\grad}{\mathrm{grad}}
\newcommand{\norm}[1]{\|#1\|}
\newcommand{\ip}[2]{\left<#1,#2\right>}
\newcommand{\eps}{\varepsilon}

\newcommand{\dbw}{\mathsf{d}_\mathrm{BW}}
\newcommand{\dbse}{\mathsf{d}_{\mathrm{BS}_\eps}}

\newcommand{\calm}{\mathcal{M}}
\newcommand{\caln}{\mathcal{N}}

\newcommand{\calf}{\mathcal{F}}
\newcommand{\calh}{\mathcal{H}}

\title{The Bures-Sinkhorn geometry as the entropic regularization of the Bures-Wasserstein geometry}

\author{Luca Brugnerotto\thanks{ENS. \emph{Email}: lbrugnerotto@clipper.ens.psl.eu}, \; Hugo Lavenant\thanks{Bocconi University, Department of Decision Sciences \& BIDSA. \emph{Email}: hugo.lavenant@unibocconi.it}, \; Stephen Zhang\thanks{Flatiron Institute \& NYU. \emph{Email}: syz@syz.id.au
}}

\date{\today}

\begin{document}

% Print page number to proofread
%\pagewiselinenumbers

\maketitle

\begin{abstract}
The Bures-Wasserstein geometry is a Riemannian geometry on the set of positive definite matrices induced by the quadratic optimal transport distance. We show how the Sinkhorn divergence, a de-biased version of entropic optimal transport, induces a smooth approximation of the Bures-Wasserstein metric tensor, we call it the Bures-Sinkhorn geometry. We study this geometry for its own sake: we show that the metric tensor extends to the whole space of symmetric matrices making it a complete smooth manifold without boundary, we compute the Levi-Civita connection, show that it has sectional curvature of mixed sign, and that the set of positive definite matrices is geodesically convex. We show an application of our results to variational inference, where the gradient flow of the Kullback-Leibler divergence is sought in the space of Gaussian measures endowed with the Bures-Sinkhorn geometry. We illustrate the resulting gradient flow in synthetic experiments.  
\end{abstract}

\section{Introduction}

\subsection{Background}

\paragraph{Bures-Wasserstein geometry} The \emph{Bures-Wasserstein geometry} \cite{Takatsu2011} is a Riemannian geometry on $\spd$, the set of positive definite matrices of size $d \times d$. That is, it is a collection of scalar products indexed by base points: for a base point $A \in \spd$ and symmetric $d \times d$ matrices $M,N \in \sym$, corresponding to tangent vectors, the Bures-Wasserstein metric tensor at $A$ is the quadratic form
\begin{equation}
\label{eq:intro_BW_metric_tensor}
g^0_A(M,N) := \frac{1}{2} \langle L_A^{-1}(M), N \rangle.
\end{equation}
In this formula, $\langle \cdot, \cdot \rangle$ is the Frobenius scalar product on matrices and $L_A : M \mapsto AM+MA$ is the Sylvester operator, as soon as $A \in \spd$ it is a linear invertible map on $\sym$. The associated Riemannian distance, the Bures-Wasserstein distance, can be computed in closed form as
\begin{equation}
\label{eq:def_BW_d}
\mathsf{d}_\mathrm{BW}(A,B) := \sqrt{\tr(A)+\tr(B)- 2 \tr( (A^{1/2} B A^{1/2})^{1/2} )}.
\end{equation}
Here $\tr$ is the trace and $A^{1/2}$ denotes the positive, symmetric square-root of a positive semidefinite matrix $A \in \symp$. 
Originating from quantum information under the name of \emph{Bures distance} \cite{bures1969extension,uhlmann1992metric}, this distance has found numerous applications in statistics and machine learning, where it is named \emph{Bures-Wasserstein distance} because of its connection to \emph{optimal transport} \cite{AGS2008,Villani2009,Santambrogio2015}. 
Recall that the quadratic Wasserstein distance between two probability measures $\mu,\nu$ over $\R^d$ is 
\begin{equation}
\label{eq:def_W2}
W_2(\mu,\nu) := \sqrt{\inf_\gamma \left\{ \iint_{\R^d \times \R^d} |x-y|^2 \, \diff \gamma(x,y) \ : \ \gamma \in \Gamma(\mu,\nu) \right\}},
\end{equation}
with $\Gamma(\mu,\nu)$ the set of couplings between $\mu,\nu$. Then $\mathsf{d}_\mathrm{BW}$ is the distance induced by $W_2$ on Gaussian measures. Specifically, if $\caln(x,A)$ denotes the Gaussian probability distribution over $\R^d$ of mean $x \in \R^d$ and positive semidefinite covariance $A \in \symp$, as has been known since the 1980's \cite{dowson1982frechet,Givens1984ACO,OLKIN1982257,Knott1984,Gelbrich1990} 
\begin{equation}
\label{eq:dbw_w2}
W^2_2(\caln(x,A),\caln(y,B)) = |x-y|^2 + \mathsf{d}_\mathrm{BW}^2(A,B).
\end{equation}

The Bures-Wasserstein manifold has been extensively studied from a geometric point of view \cite{Takatsu2011,malago2018wasserstein}, including its relations with other geometries on the space of measures \cite{bhatia2019bures}; we refer the reader to Section~\ref{sec:BW_geometry} for a brief reminder. 
The Bures-Wasserstein geometry also commonly appears to illustrate or test concepts of optimal transport and related extensions, as Gaussians are a rare class of measures for which optimal transport distances and plans can be computed in closed form. 
Among others, we mention: Wasserstein barycenters \cite{Agueh2011}, Wasserstein gradient flows \cite{lambert2022variational}, Wasserstein harmonic maps \cite{lavenant2019harmonic}, Schrödinger bridges \cite{ChenGeorgiouPavon2017LinearOT, bunne2023schrodinger}, adapted optimal transport \cite{GunasingamWong2025AdaptedGaussianOT}, or Gromov-Wasserstein distances \cite{delon2022gromov}. In addition, recently this geometry was shown to be useful for optimization over the space of matrices~\cite{han2021riemannian}: we mention variational inference \cite{lambert2022variational, diao2023forward, petit-talamon_variational_2025}, computation of barycenters \cite{chewi2020gradient}, and handling Gaussian mixtures \cite{delon2020wasserstein}.

One drawback of optimal transport is that it can be highly sensitive to perturbations: while the distance $W_2(\mu,\nu)$ behaves rather nicely when the input measures $\mu,\nu$ have density, it is typically not differentiable when the minimizer $\gamma$ in~\eqref{eq:def_W2} is not unique \cite[Section 10.2]{AGS2008}, which can happen when $\mu,\nu$ are concentrated on singular sets. At the level of the Bures-Wasserstein geometry, when $A \in \symp$ is a singular matrix, then $L_A$ is not invertible and thus $g^0_A$ is not defined. While $\mathsf{d}_\mathrm{BW}$ is a genuine distance on the full $\symp$, the metric tensor $g^0$ is only defined and of class $C^\infty$ over $\spd$ the interior of $\symp$. The singularity of the Bures-Wasserstein metric space $(\symp,\mathsf{d}_\mathrm{BW})$ at its boundary $\symp \setminus \spd$ can be described as a stratification into topological manifolds \cite[Sec.~5]{Takatsu2011}, indexed by the rank of the matrices.

\paragraph{Sinkhorn divergence and its geometry}
One way to cope with the non-smoothness of optimal transport is by regularizing it with an entropic penalty, as understood and rediscovered several times in different contexts \cite{yuille1994statistical,chui2000new,Cuturi2013,Leonard2014}. For a parameter $\eps > 0$, the entropy-regularized optimal transport problem is
\begin{equation*}
\OT_\eps(\mu,\nu) = \inf_\gamma \left\{ \iint_{\R^d \times \R^d} |x-y|^2 \, \diff \gamma(x,y) + 4 \eps \KL(\gamma|\mu \otimes \nu) \ : \ \gamma \in \Gamma(\mu,\nu) \right\}, \label{eq:eot}
\end{equation*}
where $\KL(\alpha|\beta) = \int \log \left( \frac{\diff \alpha}{\diff \beta} \right) \diff \alpha$ denotes the Kullback-Liebler divergence, or relative entropy, between distributions; here it is taken between the coupling $\gamma \in \Gamma(\mu,\nu)$ and the product measure $\mu \otimes \nu$. 
We have $\OT_0 = W_2^2$, and our convention for the strength of the regularization is $4\eps$ instead of the canonical choice $\eps$: the chosen factor simplifies the formula later. 

For a fixed $\eps > 0$, the expression $\OT_\eps(\mu,\nu)$ depends smoothly on its inputs \cite{feydy2019interpolating}. However, it loses some desirable properties of a loss function as $\OT_\eps(\mu,\mu) > 0$ and generically $\OT_\eps(\mu,\cdot)$ is not minimized at $\mu$. As suggested in \cite{Genevay:Loss} and analyzed theoretically in \cite{feydy2019interpolating}, to have a positive definite loss function it is enough to consider the de-biased version of the entropic optimal transport problem, called the \emph{Sinkhorn divergence}:
\begin{equation}
\label{eq:def_S_eps}
S_\eps(\mu,\nu) := \OT_\eps(\mu,\nu) - \frac{1}{2} \OT_\eps(\mu,\mu) - \frac{1}{2} \OT_\eps(\nu,\nu).
\end{equation}
This quantity is the closest entropic analog to $W_2^2$, in the sense $S_\eps(\mu,\nu) \geq 0$ with equality if and only if $\mu = \nu$. However, $\sqrt{S_\eps}$ is not a distance \cite[Sec.~7]{lavenant2024riemannian}, a fortiori it cannot be a Riemannian distance. This was the starting point of \cite{lavenant2024riemannian}, which used the Hessian of $S_\eps$ on the diagonal $\mu = \nu$ to define a metric tensor, and hence a Riemannian geometry, on the space of probability distributions for a fixed regularization level $\eps > 0$. Follow-up works to \cite{lavenant2024riemannian} include: \cite{hardion2025gradient}, which study gradient flows of potential energies in this geometry; \cite{mordant2026convergence}, which study the limit $\eps \to 0$ of the metric tensor for point clouds; \cite{lavenant2026approximation}, studying numerical approximation of the associated Riemannian distance; \cite{saidi2026second}, showing that this geometry is smooth enough for most geometric quantities to be approximated at a parametric rate from a statistical point of view; and \cite{navas2026information}, which studies smooth submanifolds in this geometry through the lens of information geometry. 

\subsection{Outline of the contributions}

\paragraph{Bures-Sinkhorn metric tensor}
Our first contribution, in Section~\ref{sec:BS_tensor}, is the computation of the Sinkhorn metric tensor $g^\varepsilon$, that is, the Hessian of $S_\eps$, for Gaussians. While the formula in one dimension was already derived in \cite{lavenant2024riemannian}, it was left open to extend it to higher dimension. The expression of the Sinkhorn divergence between Gaussians is already known in closed form \cite{janati2020entropic,minh2023entropic,yun2025spectral}, but the explicit formula for its induced metric is the first contribution of the present work.
While its derivation is technical, the result is remarkably simple: for a smooth curve $(A_t)_t$ in $\spd$,
\begin{equation}
\label{eq:intro_expansion_Sinkhorn}
\lim_{t \to 0} \frac{S_\eps(\caln(0,A_0),\caln(0,A_t))}{t^2} = \frac{1}{2} \langle L_{(A_0^2 + \eps^2 \id)^{1/2}}^{-1}(\dot{A}_0), \dot{A}_0 \rangle =: g^\varepsilon_{A_0}(\dot{A}_0, \dot{A}_0). 
\end{equation}
Several comments are in order: first, considering Gaussian measures does not fall directly in the framework of \cite{lavenant2024riemannian} which considers measures with compact support. It does not prevent us from doing the expansion~\eqref{eq:intro_expansion_Sinkhorn}, and most of the technicalities of functional analysis of \cite{lavenant2024riemannian} disappear as we are looking at $\spd$ a finite dimensional space. Second, we restrict ourselves to centered Gaussian measures because the Sinkhorn divergence also satisfies the Pythagorean identity (see e.g. \cite[Lem.~1]{janati2020entropic} or \cite[Proposition 5.13]{lavenant2024riemannian})
\begin{equation}
\label{eq:pythagore_sinkhorn}
S_\eps(\caln(x,A),\caln(y,B)) = |x-y|^2+ S_\eps(\caln(0,A),\caln(0,B))),   
\end{equation}
meaning the effects of the mean and the covariance decouple. Third, we can recognize in \eqref{eq:intro_expansion_Sinkhorn} the form of the Bures-Wasserstein metric tensor $g^0$, but evaluated at the matrix $(A_0^2 + \eps^2 \id)^{1/2}$ instead of $A_0$. Remarkably, the matrix $(A_0^2 + \eps^2 \id)^{1/2}$ belongs to $\spd$ even if $A_0 \in \symp$. In fact, this holds even if $A_0$ is \emph{any} symmetric matrix, not necessarily positive semidefinite. It is thus very natural to define the manifold as the space $\sym$ of all symmetric matrices, even though we lose the link with transport between Gaussian measures when the matrices have negative eigenvalues.

\begin{defn}[Bures-Sinkhorn manifold]\label{defn_BS}
For $d \geq 1$ and $\eps > 0$, the Bures-Sinkhorn manifold is the space $\sym$ of $d \times d$ symmetric matrices endowed with the metric tensor
\begin{equation*}
g^\eps_A(M,N) := \frac{1}{2} \langle M, L_{(A^2 + \eps^2 \id)^{1/2}}^{-1}(N) \rangle, \qquad A \in \sym, \; M,N \in \sym.
\end{equation*}
\end{defn}

\noindent Clearly, for a fixed $\eps > 0$ this is a $C^\infty$ manifold: adding entropy we indeed gain smoothness. As $\eps \to 0$, the metric tensor $g^\eps$ converges to $g^0$ uniformly over compact subsets of $\spd$: the Bures-Sinkhorn geometry is an approximation of the Bures-Wasserstein one. In the opposite limit $\eps \to \infty$, the rescaled metric $4\eps g^\eps$ converges uniformly on compact subsets of $\sym$ to the flat Frobenius metric.

\begin{remark}
Consider $\phi_\eps : \sym \to \spd$ defined by $\phi_\eps(A) = (A^2 + \eps^2 \id)^{1/2}$. This map is not a (local) isometry between the Bures-Sinkhorn manifold and the Bures-Wasserstein manifold. Indeed, the pull-back of the Bures-Wasserstein metric tensor by $\phi_\eps$ at the point $A$ is given by $(M,N) \mapsto g^0_{\phi_\eps(A)}(D \phi_\eps(A)[M],D \phi_\eps(A)[N])$, it is not $g^0_{\phi_\eps(A)}(M,N)$ the Bures-Sinkhorn metric tensor.  
\end{remark}

\paragraph{Riemannian geometry of the Bures-Sinkhorn manifold} Our second set of contributions, in Section~\ref{sec:BS_geometry}, is a thorough study of the Riemannian geometry induced by the Bures-Sinkhorn metric tensor.
We compute the Levi-Civita connection, show that the sectional curvature takes both positive and negative values, derive the equation of the geodesics and show completeness. Interestingly, we prove that $\spd$ and $\symp$ are geodesically convex for the Bures-Sinkhorn geometry, and here the metric tensor is smooth up to the boundary.

\paragraph{Gradient flow and application to variational inference}
One remarkable recent use of the Bures-Wasserstein geometry is optimization over the space of Gaussian measures. 
Following~\cite{lambert2022variational}, we concentrate on the gradient flow of the Kullback-Leibler divergence with respect to a fixed target measure $\pi$: minimizing $\KL(\cdot|\pi)$ in the set of Gaussian measures is equivalent to the problem of Gaussian Variational Inference (G-VI) \cite{blei2017variational,lambert2022variational, petit-talamon_variational_2025}.
Our third set of contributions, in Sections~\ref{sec:gradient_hessians} and~\ref{sec:Variational_inference} is the theoretical and numerical study of the gradient flow of $(x,A) \mapsto \KL(\caln(x,A)|\pi)$ when we put the Bures-Sinkhorn geometry on $\spd$, providing an alternative approach to solve G-VI compared to the classical Bures-Wasserstein gradient flow.
We first derive the expressions for gradients and Hessians in the Bures-Sinkhorn manifold in Section~\ref{sec:gradient_hessians}. We show in particular that the differential entropy is geodesically convex in $(\spd,g^\eps)$, but that generically the Kullback-Leibler divergence with respect to a log-concave measure may not be. Still, in Section~\ref{sec:Variational_inference}, relying on a Polyak-Łojasiewicz inequality, we prove exponential convergence of the gradient flow for strongly log-concave targets. We show also that the gradient flow in the Bures-Sinkhorn geometry can be implemented for the same computational cost as in the Bures-Wasserstein geometry, and study its behavior in synthetic experiments. 

\begin{remark}
The Wasserstein distance $W_2$, as well as $\OT_\eps$ and $S_\eps$ are left unchanged by isometries of the underlying space $\R^d$. For Gaussian measures, it means that all these quantities, as well as $g^0$ and $g^\eps$, are invariant under the group action $U\cdot A := U A U^\top$ for $U$ in the orthogonal group. We will use implicitly this invariance when doing this computation by assuming that a matrix $A$ can always be chosen diagonalizable, up to changing basis.   
\end{remark}

\begin{remark}
The set of non-singular Gaussian measures, seen as a subset of the set of probability measures with finite second moments, is geodesically convex in the Wasserstein geometry: the geodesic between non-singular Gaussians with respect to $W_2$ (in the metric sense) is still a Gaussian. We do not know if this is still the case in the geometry of Sinkhorn divergences. While this is an interesting question in itself, it is orthogonal to the present work which restricts from the very beginning to studying the manifold of (non-negative) matrices.  
\end{remark}

\subsection{Notations}
\label{subsec:notation}

\paragraph{The manifold structure}
In the sequel, we will consider subsets of the space $\sym$ of $d \times d$ symmetric matrices with real coefficients, specifically $\spd$ the set of symmetric positive definite matrices, and $\symp$ the space of positive semidefinite matrices. As $\sym$ is a Euclidean space, it has the structure of a differentiable manifold. At each point $A\in\sym$, the associated tangent space $T_A\sym$ will always be identified canonically with the Euclidean space $\sym$. Since $\spd$ is an open subset of $\sym$, it inherits the same manifold structure. The $d \times d$ identity matrix is denoted by $\id$, and $\bm{1}$ denotes a vector of ones.

\paragraph{The flat geometry}
On $\R^d$, $x \cdot y$ and $|x|$ denote respectively the Euclidean scalar product and norm.
We write $\tr(A)$ and $A^\top$ for respectively the trace and the transpose of a matrix $A$.
If $A,B$ are two matrices we write $\langle A,B \rangle = \tr(A^\top B)$ and $\| A \|^2 = \tr(A^\top A)$ for the Frobenius scalar product and norm. In particular, $\langle \cdot, \cdot \rangle$ makes $\sym$ a Euclidean space. 
% On the other hand $x \cdot y$ and $|x|$ denote respectively the Euclidean scalar product and norm on $\R^d$. 

\paragraph{Matrix inequalities and calculus}
For $A,B \in \sym$, we write $A \preceq B$ if the matrix $B-A$ belongs to $\symp$, equivalently if $\langle A,C \rangle \leq \langle B,C \rangle$ for all $C \in \symp$. 
We recall that $A^{1/2}$ denotes the symmetric square root of $A \in \symp$, it is the only matrix $B \in \symp$ such that $B^2 = A$. We also denote by $L_A$ the linear operator on $\sym$ defined as $L_A(M) = AM +MA$. It is an invertible operator if $A \in \spd$. If $f : \R \to \R$, we recall that we can extend canonically to a function $f:\sym \to \sym$, the details are in Appendix~\ref{sec:matrix_calculus}. As it will be convenient, throughout we write 
\begin{equation*}
A^\eps := (A^2 + \eps^2 \id)^{1/2}.
\end{equation*}

\paragraph{Differential calculus}
If $f$ is a function defined between vector spaces (e.g. a function between $\sym$ and $\sym$), we write $D f (A)[M]$ the directional derivative of $f$ in the direction $M$ at $A$, defined as 
\begin{equation*}
Df(A)[M] = \lim_{t \to 0} \frac{f(A+tM) - f(A)}{t}. 
\end{equation*}
When $f$ is real-valued, we write $Df(A)$ for the Euclidean gradient of $f$ at $A$, meaning $Df(A)[M] = \langle Df(A),M \rangle$. The second order directional derivative are denoted $D^2 f(A)[M,N]$. Specific notations for gradient and Hessians in Riemannian geometry are introduced in Section~\ref{sec:gradient_hessians}.

\section{Reminder on the Bures-Wasserstein geometry}
\label{sec:BW_geometry}

In this section we recall briefly some results on the Bures-Wasserstein manifold, see e.g. \cite{Takatsu2011,bhatia2019bures,malago2018wasserstein} for a complete picture. 

\begin{defn}
    The Bures-Wasserstein manifold is the Riemannian manifold $(\spd,g^0)$ where the metric tensor $g^0$ is defined in~\eqref{eq:intro_BW_metric_tensor}.
\end{defn}

This is a $C^\infty$ Riemannian manifold. Recall that in a manifold $(\calm,g)$ the Riemannian distance is defined as 
\begin{equation}
\label{eq:def_Riemann_distance}
\mathsf{d}^2_g(A,B) = \inf_{(P_t)_t} \left\{ \int_0^1 g_{P_t}(\dot{P}_t,\dot{P}_t) \, \diff t \ : \ (P_t)_t \in C^1([0,1],\calm), \; P_0 = A \text{ and } P_1 = B  \right\}, 
\end{equation}
with the curves realizing the infimum called the minimizing geodesics.
In the case of the Bures-Wasserstein manifold this distance, and the minimizing geodesics, can be computed in closed form. 

\begin{theorem}
\label{thm:Wasserstein_geodesic}
Let $A,B\in\spd$. There is a unique geodesic joining $A$ to $B$ in the Riemannian manifold $(\spd,g^0)$. It is given by 
\begin{equation*}
    P_t=Z_tZ_t^\top \qquad \text{with} \qquad Z_t=(1-t)A^{1/2}+tBA^{1/2}(A^{1/2}BA^{1/2})^{-1/2}.
\end{equation*}
Moreover, the Riemannian distance is the Bures-Wasserstein distance $\mathsf{d}_\mathrm{BW}$ as defined in~\eqref{eq:def_BW_d}. 
\end{theorem}

\noindent It follows from the expression of the geodesics that $(\spd,g^0)$ is not complete: for $t\in[0,1]$, $Z_t$ has positive eigenvalues but it is not the case for all $t\in\R$ and in general, there exists some $t_0\in\R$ such that $Z_{t_0}$ is non invertible and then $ P_{t_0} \notin\spd$. In other words, the boundary is reached by the extension of the geodesic in finite time. %This phenomenon already exists and can easily be checked in dimension $d=1$. 

The metric completion of $(\spd,\dbw)$ is $(\symp,\dbw)$, however $g^0_A$ cannot be extended by continuity to $\symp \setminus \spd$, so we cannot see $(\symp,g^0)$ as a smooth manifold with boundary. 
If $A,B \in \symp$ are singular, it is still possible to define geodesics in the sense of optimal transport. They may not be unique though and their structure is much more subtle, we refer to \cite{yun2025gaussian} for a comprehensive study. 

The curvature was derived in~\cite{Takatsu2011} and the Levi-Civita connection in~\cite{malago2018wasserstein}, while formula for gradient and Hessians can be found in~\cite{lambert2022variational}: these results will be recalled later in the work when we compute the counterpart in the Bures-Sinkhorn geometry.

\begin{remark}
\label{rk:Otto_submersion}
One key tool to analyze the geometry of the Bures-Wasserstein space is Otto's submersion, described formally in~\cite{otto2001geometry} for the full Wasserstein space of probability measures. In the particular case of Gaussians, we introduce the map $\pi:\mathrm{GL}(\R^d)\to\spd$ defined by $\pi(M)=MM^\top$, with $\mathrm{GL}(\R^d)$ the group of invertible matrices. The space $\mathrm{GL}(\R^d)$ is endowed with the flat geometry, and the Bures-Wasserstein metric is the one on $\spd$ which makes $\pi$ a Riemannian submersion. The explicit formula for geodesics of Theorem~\ref{thm:Wasserstein_geodesic} is derived with the help of this submersion in \cite{Takatsu2011,bhatia2019bures}, by submersing (horizontal) geodesics of the space $\mathrm{GL}(\R^d)$ into $\spd$. The computation of the curvature also follows from this submersion with the help of O'Neill's formula~\cite{Takatsu2011}. 
\end{remark}

We close this section explaining how the metric tensor can be derived directly from the expression of the optimal transport cost. Specifically, we claim that for $A \in \spd$ and $M \in \sym$, if $(A_t)_t$ is a smooth curve with $A_0 = A$ and $\dot{A}_0 = M$, 
\begin{equation}
\label{eq:formula_link_OT_g0}
g^0_A(M,M) = \lim_{t \to 0} \frac{\dbw^2(A_0,A_t)}{t^2} = \lim_{t \to 0} \frac{W^2_2(\caln(0,A_0),\caln(0,A_t))}{t^2}.
\end{equation}
Indeed, the first equality would be true for any Riemannian metric tensor, we use only that $\dbw$ is the Riemannian distance associated to $g^0$: it can be checked easily by working in normal coordinates around $A$. The second equality follows from~\eqref{eq:dbw_w2}.

\section{The Bures-Sinkhorn metric tensor}
\label{sec:BS_tensor}

The starting point of the work~\cite{lavenant2024riemannian} is to take the expansion~\eqref{eq:formula_link_OT_g0}, substitute the squared Wasserstein distance $W_2^2$ by the Sinkhorn divergence $S_\varepsilon$, and use this as the \emph{definition} of a metric tensor. For Gaussian measures the expression of $\OT_\varepsilon$ was already derived in \cite{janati2020entropic}, see also \cite{minh2023entropic,yun2025spectral} for extensions to infinite dimensional spaces. Following \cite[Thm.~1]{janati2020entropic}, with our choice of regularization $4\varepsilon$ we have  
\begin{multline}
\label{eq:formula_OT_eps_Gaussian}
\OT_\eps(\caln(0,A),\caln(0,B))=\tr(A)+\tr(B)-2\tr((A^{1/2}BA^{1/2}+\eps^2\id)^{1/2})\\
+2d\eps(1-\log(2\eps))+2\eps\log\det\left((A^{1/2}BA^{1/2}+\eps^2\id)^{1/2}+\eps\id\right).
\end{multline}
It is also possible to deduce the expression of $S_\varepsilon$ from its definition~\eqref{eq:def_S_eps} and~\eqref{eq:formula_OT_eps_Gaussian}, it was already done in \cite{minh2023entropic}. However, as we do not use it later, we spare the reader with displaying such a lengthy formula. 
Our first main result is that, even though the expression for $\OT_\varepsilon$ is quite heavy, the asymptotic expansion is remarkably simple. 

\begin{theorem}
\label{thm:BS_metric}
Let $\eps>0$, $A\in\spd$, and $M\in\sym$. Let $I\subseteq \R$ an open interval containing $0$ and $(A_t)_{t\in I}$ a smooth path in $\spd$ such that $A_0=A$ and $\dot{A}_0=M$. Then 
\begin{equation*}
\lim_{t\to 0}\frac{S_\eps(\caln(0,A_t),\caln(0,A))}{t^2}=\frac{1}{2} \langle L_{(A^2+\eps^2\id)^{1/2}}^{-1}(M), M \rangle
\end{equation*}
\end{theorem}

\noindent We note that for $d=1$, the result was already derived in \cite[Thm.~6.1]{lavenant2024riemannian}. Recalling that $A^\eps = (A^2 + \eps^2 \id)^{1/2}$, the conclusion of the theorem rewrites
\begin{equation*}
    \lim_{t\to 0}\frac{S_\eps(\caln(0,A_t),\caln(0,A))}{t^2}=\frac{1}{2} \langle L_{A^\eps}^{-1}(M), M \rangle=g^0_{A^\eps}(M,M) = \frac{1}{2} \sum_{i,j=1}^d \frac{M_{ij}^2}{\sqrt{a_i^2 + \eps^2} + \sqrt{a_j^2 + \eps^2}},
\end{equation*}
where the last equality holds if $A$ is diagonal with diagonal coefficients $(a_i)_{i =1, \ldots, d}$ and $(M_{ij})_{ij}$ are the entries of $M$.
Consequently, it is natural to define the Bures-Sinkhorn metric tensor as $g^\eps_A:=g^0_{A^\eps}$ for all $A\in\spd$.
A fundamental remark is that the formula for $A^\eps$ makes sense and is a positive definite matrix even if $A$ is just symmetric. Thus we can extend our manifold to the whole set $\sym$, see Definition~\ref{defn_BS} above. 

We move to the proof of Theorem~\ref{thm:BS_metric}. We follow the same strategy as in \cite[Sec.~3]{lavenant2024riemannian}: we have to differentiate twice $\OT_\eps$. Differentiating once yields the Schrödinger potentials, and to take one more derivative we differentiate the Schrödinger system. We rely for that on several results of \cite{janati2020entropic}, not only their formula~\eqref{eq:formula_OT_eps_Gaussian}.

\begin{proof}[Proof of Theorem \ref{thm:BS_metric}]
\emph{1st step: rewriting.}
As $(t,s) \mapsto \OT_\eps(\caln(0,A_t),\caln(0,A_s))$ is smooth, given the definition of $S_\eps$ in~\eqref{eq:def_S_eps} and using elementary calculus \cite[Lem.~3.11]{lavenant2024riemannian} we have 
\begin{equation}
\label{eq:hessian_sinkhorn}
\lim_{t\to 0}\frac{S_\eps(\caln(0,A_t),\caln(0,A))}{t^2}=-\frac{1}{2} \left. \frac{\partial^2}{\partial t \partial s} \OT_\eps(\caln(0,A_t),\caln(0,A_s)) \right|_{(t,s)=(0,0)}.
\end{equation}
As announced we need to differentiate twice $\OT_\varepsilon$.

\emph{2nd step: taking one derivative}. Though we could directly differentiate the expression~\eqref{eq:formula_OT_eps_Gaussian}, we use the result of~\cite{janati2020entropic} which give a bit more structure because they relate to first derivative to the Schrödinger potentials. Specifically, Prop.~6(ii) with Eqs.~(18) and~(20) in \cite{janati2020entropic} yield
\begin{equation}
\label{eq:theorem_proof_one_derivative}
\left. \frac{\partial}{\partial t}\OT_\eps(\caln(0,A_t),\caln(0,A_s)) \right|_{t=0} = \langle M, 2 \eps A^{-1} + \id - F_{0,s} \rangle,
\end{equation}
where for any $t,s$, the pair $(F_{t,s},G_{t,s})$ of symmetric positive definite matrices is the unique solution to the Schrödinger system 
\begin{equation}
\label{eq:Schrödinger_system}
\begin{cases}
F_{t,s} = 2 \eps A_t^{-1} + G_{t,s}^{-1}, \\
G_{t,s} = 2 \eps A_s^{-1} + F_{t,s}^{-1}.
\end{cases}
\end{equation}
To take the second derivative, we need to differentiate $F_{0,s}$ with respect to $s$.

\emph{3rd step: differentiating the system~\eqref{eq:Schrödinger_system}}. When $t=s =0$ so that $A_t = A_s = A$, by symmetry $F_{t,s} = G_{t,s}$ and the explicit solution to~\eqref{eq:Schrödinger_system} is easily found to be
\begin{equation*}
F_{0,0} = G_{0,0} = \eps A^{-1} + (\eps^2 A^{-2} + \id)^{1/2} =  A^{-1} (\eps \id + A^\eps) =: \bar{F},
\end{equation*}
see also \cite[Cor.~1]{janati2020entropic}.
We call $P,Q \in \sym$ the derivatives of respectively $F_{t,s}$ and $G_{t,s}$ with respect to $s$ at $t=s=0$. Differentiating~\eqref{eq:Schrödinger_system} with respect to $s$, which can be justified by the implicit function theorem, we have 
\begin{equation*}
\begin{cases}
P = - \bar{F}^{-1} Q \bar{F}^{-1}, \\
Q = - 2 \eps A^{-1} M A^{-1} - \bar{F}^{-1} P \bar{F}^{-1}.
\end{cases}
\end{equation*}
By substitution we obtain that $P$ solves $P = 2 \eps \bar{F}^{-1} A^{-1} M A^{-1} \bar{F}^{-1} + \bar{F}^{-2} P \bar{F}^{-2}$. To conclude we write the matrices entry-wise. Without loss of generality we pick an orthonormal basis where $A$ is a diagonal, we write $(a_i)_{i=1 \ldots d}$ for the diagonal entries of $A$. We also write $\alpha_i = \sqrt{a_i^2 + \eps^2}$, it corresponds to diagonal entries of the matrix $(A^2 + \eps^2 \id)^{1/2}$. Finally we write $M_{ij}$ and $P_{ij}$ for the entries of the matrix $M$ and $P$. With these notations the previous equation rewrites 
\begin{equation*}
P_{ij} = \frac{2 \eps}{(\alpha_i + \eps)(\alpha_j+\eps)} M_{ij} + \frac{a_i^2 a_j^2}{(\alpha_i+\eps)^2(\alpha_j + \eps)^2} P_{ij}.
\end{equation*}
Using $a_i^2 = (\alpha_i + \eps)(\alpha_i - \eps)$, after simplification we obtain 
\begin{equation*}
\frac{2 \eps}{(\alpha_i + \eps)(\alpha_j+\eps)} M_{ij} = \left( 1- \frac{(\alpha_i - \eps)(\alpha_j - \eps)}{(\alpha_i + \eps)(\alpha_j + \eps)} \right)P_{ij} = \frac{2 \eps (\alpha_i + \alpha_j)}{(\alpha_i + \eps)(\alpha_j + \eps)} P_{ij}.
\end{equation*}
Thus we have $P_{ij} = M_{ij}/(\alpha_i + \alpha_j)$, which means
\begin{equation*}
P = L_{A^\eps}^{-1}(M).
\end{equation*} 

\emph{4th step: conclusion}. We start from~\eqref{eq:hessian_sinkhorn}, plug in~\eqref{eq:theorem_proof_one_derivative}, and then when differentiating with respect to $s$ we obtain, with our definition of $P$ and the result of the 3rd step
\begin{align*}
\lim_{t\to 0}\frac{S_\eps(\caln(0,A_t),\caln(0,A))}{t^2}& =-\frac{1}{2} \left. \frac{\partial^2}{\partial t \partial s} \OT_\eps(\caln(0,A_t),\caln(0,A_s)) \right|_{(t,s)=(0,0)} \\
& = - \frac{1}{2} \left. \frac{\partial}{\partial s} \langle M, 2 \eps A^{-1} + \id - F_{0,s} \rangle  \right|_{s=0} = \frac{1}{2}\langle M, P \rangle = \frac{1}{2} \langle M, L_{A^\eps}^{-1}(M) \rangle. \qedhere
\end{align*}
\end{proof}

\section{Geometry of the Bures-Sinkhorn manifold}
\label{sec:BS_geometry}

Introduced in Definition~\ref{defn_BS}, the Bures-Sinkhorn manifold $(\sym,g^\varepsilon)$ is a $C^\infty$ Riemannian manifold without boundary.
Clearly, as $\eps \to 0$ and on $\spd$ the metric $g^\eps$ converges locally uniformly in $C^\infty$ to $g^0$ the Bures-Wasserstein metric. On the other hand if $\eps \to \infty$ then $A^\eps/\eps \to \id$, and thus $4 \eps g^\eps$ converges locally uniformly in $C^\infty$ to $\langle \cdot, \cdot \rangle$ the flat metric.

In this section we study the Bures-Sinkhorn geometry for its own sake, forgetting how we derived it in Theorem~\ref{thm:BS_metric}. We compute the Levi-Civita connection, prove that the curvature is of mixed sign, and from the equation of the geodesics we prove that the manifold is complete. We also study the sets $\spd,\symp \subset \sym$ and show they are geodesically convex.
We refer e.g. to \cite{lee_intro} for the concepts of Riemannian geometry needed to understand the context of this section. 

\subsection{Levi-Civita connection and curvature}

\paragraph{The Levi-Civita connection}
Given $X,Y: \sym \to \sym$ which are smooth vector fields on the Bures-Sinkhorn manifold, we are interested in computing $\nabla^\eps_X Y : \sym \to \sym$ the Levi-Civita connection. If $\eps = 0$, that is, in the Bures-Wasserstein manifold, the computation was already done in \cite{malago2018wasserstein}, see also Remark~\ref{rk:curvature_BW} below. We recall that our notations for differentials can be found in Section~\ref{subsec:notation}.

\begin{theorem}
\label{thm:levi_civita}
The Levi-Civita connection $\nabla^\eps$ of the Bures-Sinkhorn manifold is given by, for any smooth vector fields $X, Y$ and any $A\in\sym$, defining $P = L_{A^\eps}^{-1}(X(A))$ and $Q = L_{A^\eps}^{-1}(Y(A))$,
\begin{equation*}
(\nabla_X^\eps Y)(A)=DY(A)[X(A)]-(P A Q + Q A P ).
\end{equation*}
\end{theorem}

\begin{proof}
We need to differentiate the metric tensor, and we follow the same path as \cite{malago2018wasserstein}. For a fixed base point $A \in \sym$, let us take three tangent directions $M,N,K \in \sym$. For simplicity, we write $P,Q$ and $R$ for respectively $L_{A^\eps}^{-1}(M)$, $L_{A^\eps}^{-1}(N)$ and $L_{A^\eps}^{-1}(K)$.
Call $\phi_\eps(A) := A^\eps = (A^2 + \eps^2 \id)^{1/2}$. From Appendix~\ref{sec:matrix_calculus}, we have for any direction $K$ that $D \phi_\eps(A)[K] = (L_A \circ L_{A^\eps}^{-1})(K) = L_A(R)$. Thus, in the space of linear maps over $\sym$, 
\begin{equation*}
D (L_{A^\eps}^{-1})[K] = - L_{A^\eps}^{-1} \circ L_{L_A(R)} \circ  L_{A^\eps}^{-1}. 
\end{equation*}
With the self-adjointness of the Sylvester operators for the canonical scalar product, we can compute the following directional derivative (when changing $A$) 
\begin{align*}
D g^\eps_A(M,N)[K] & = \frac{1}{2} D \langle L_{A^\eps}^{-1}(M), N  \rangle [K] \\
& = - \frac{1}{2} \langle  ( L_{A^\eps}^{-1} \circ L_{L_A(R)} \circ  L_{A^\eps}^{-1})(M),N \rangle \\
& = - \frac{1}{2} \langle L_{L_A(R)}(P) ,  Q \rangle  = - \frac{1}{2} \tr( QARP + QRAP + QPAR + QPRA) 
\end{align*}
Thus, when symmetrizing in $M,N,K$ and by the invariance of the trace under cyclic permutations, and after simplification we find
\begin{align*}
D g^\eps_A(K,M)[N] & + D g^\eps_A(N,K)[M]  - D g^\eps_A(M,N)[K] \\
& =  \frac{1}{2} \langle R, - L_A(P)Q-Q L_A (P) - L_A(Q)P - P L_A (Q) +  L_A(PQ + QP)  \rangle  \\
& = - \langle R,  PAQ + QAP \rangle = - 2 g^\eps(K, PAQ + QAP).
\end{align*}
From Koszul’s formula (see e.g. \cite[Cor.~5.11]{lee_intro}), we deduce the Levi-Civita connection for constant vector fields:
\begin{equation*}
\nabla_M^\eps N(A) = - (PAQ + QAP).
\end{equation*}

Taking $M,N$ and $K$ to be elements of the canonical basis of $\sym$ we obtain the Christoffel symbols in this basis, and from it the conclusion of the theorem.
Equivalently, if the vector field is not constant we use that $\nabla^\eps_{fX+gY}Z=f\nabla^\eps_XZ+g\nabla^\eps_YZ$ and $\nabla^\eps_X(fY)=f\nabla^\eps_XY+ Df[X] Y$, so we just express our vector fields $X$ and $Y$ in a fixed basis of $\sym$.
\end{proof}

\begin{remark}
\label{rk:curvature_BW}
The work~\cite{malago2018wasserstein} already derived the Levi-Civita connection in the case $\varepsilon = 0$. With $P = L_A^{-1}(X(A))$ and $Q = L_A^{-1}(Y(A))$, they obtain
\begin{equation*}
(\nabla^0_XY)(A) =DY(A)[X] 
-\{PY(A)+QX(A)-A PQ-AQP\}_S
\end{equation*}
where $\{ \cdot \}_S$ stands for the symmetrized matrix. It coincides with the expression of Theorem~\ref{thm:levi_civita}, indeed the expression can be simplified as $X(A) = AP+PA$ and $Y(A) = AQ + QA$.
\end{remark}

\paragraph{The curvature of the Bures-Sinkhorn manifold}
We explain briefly that the curvature of the Bures-Sinkhorn manifold is indefinite when $d \geq 2$. 
On the other hand, the Bures-Wasserstein manifold, recovered when $\eps = 0$, has non-negative sectional curvature~\cite[Thm.~B]{Takatsu2011}. This is a consequence of O'Neill's formula and the Riemannian submersion discussed in Remark~\ref{rk:Otto_submersion}; and there are points where the sectional curvature is strictly positive.
From the $C^\infty$ convergence of $g^\eps$ to $g^0$ on compact sets of $\spd$, we deduce that some sectional curvature of the Bures-Sinkhorn manifold is positive, at least for $\eps$ small enough.
From $\eps g^{\eps}_{\eps A} = g^1_A$, this positive curvature extends for any $\eps > 0$. We will not compute the full curvature tensor, we simply provide an example showing that the sectional curvature can also be negative, even on $\spd$. 

\begin{example}[The sectional curvature takes negative values]
\label{ex:negative_curvature}
In $d=2$, we consider the fields
\begin{equation*}
X(A) := A^\eps = (A^2 + \eps^2 \id)^{1/2}, \qquad Y = X J + J X \quad \text{with} \quad J = \begin{pmatrix}
0 & 1 \\
1 & 0
\end{pmatrix}, \qquad Z(A) := AJ + JA.
\end{equation*}
Let us also consider $I(A) := A$ the identity field. 
We have $D X(A) = L_{X(A)}^{-1} \circ L_A$, while $DY(A) = L_J \circ L_{X(A)}^{-1} \circ L_A$, moreover $L_A$ and $L_{X(A)}$ commute. From the expression of the Levi-Civita connection we obtain $\nabla^\eps_Y X = \nabla^\eps_X Y =  \frac{1}{2}Z$ so that the Lie-Bracket $[X,Y]$ vanishes. Thus the sign of the sectional curvature is given by $g^\eps(\nabla^\eps_X \nabla^\eps_Y Y - \nabla^\eps_Y \nabla^\eps_X Y, X)$. Moreover we also find $\nabla^\eps_Y Y(A) =  2A = 2 I(A)$. Using that $A$ and $A^\eps$ commute together with $J^2 = \id$,
\begin{align*}
(\nabla^\eps_X \nabla^\eps_Y Y - \nabla^\eps_Y \nabla^\eps_X Y)(A) & = 2 \nabla^\eps_X I(A) - \frac{1}{2} \nabla^\eps_Y Z(A) \\
& = 2\left(A^\eps - \frac{1}{2} (A^\eps)^{-1} A^2 \right) - \frac{1}{2} \left(2 (J A^\eps J + A^\eps) - JAQ - QAJ \right), 
\end{align*}
with $Q := L_{A^\eps}^{-1}(Z(A)) = (L_{A^\eps}^{-1} \circ L_A)(J)$.
As $L_{A^\eps}^{-1}(X) = \frac{1}{2} \id$, to compute $g^\eps(\nabla^\eps_X \nabla^\eps_Y Y - \nabla^\eps_Y \nabla^\eps_X Y, X)$ we just have to take $1/4$ of the the trace of the previous expression. Taking a diagonal matrix $A = \mathrm{diag}(a,b)$, and with $\alpha = \sqrt{a^2 + \eps^2}$ and $\beta = \sqrt{b^2 + \eps^2}$ the diagonal coefficients of $A^\eps = X(A)$, we find $Q = \frac{a + b}{\alpha + \beta} J$ and thus
\begin{align*}
g^\eps(\nabla^\eps_X \nabla^\eps_Y Y - \nabla^\eps_Y \nabla^\eps_X Y, X) & = \frac{1}{4} \left( 2 \tr(A^\eps) - \tr((A^\eps)^{-1} A^2) - 2 \tr(A^\eps) + \frac{a+b}{\alpha + \beta} \tr(A) \right)  \\
&= \frac{1}{4} \frac{(a+b)^2}{\alpha + \beta} - \frac{1}{4} \left( \frac{a^2}{\alpha} + \frac{b^2}{\beta} \right).  
\end{align*}
By convexity of $(x,y) \mapsto \frac{y^2}{x}$ this quantity is non-positive, it can be checked to be negative as soon as $a,b > 0$ and $a \neq b$, .  
\end{example}

\subsection{Geodesics and completeness of the Bures-Sinkhorn manifold}

By a geodesic, we mean a curve solving the geodesic equation in the usual sense of Riemannian geometry. This is in distinction to \emph{minimizing} geodesics which are solutions to the problem~\eqref{eq:def_Riemann_distance}, as it is well understood that all minimizing geodesics are geodesics but not necessarily the converse.

\begin{theorem}
A smooth curve $(A_t)_t$ is a geodesic in the Bures-Sinkhorn manifold if and only if
\begin{equation}\label{eq:geodesics}
\ddot{A_t}=2 L_{A_t^\eps}^{-1}(\dot{A}_t)A_tL_{A_t^\eps}^{-1}(\dot{A}_t).
\end{equation}
\end{theorem}

\begin{proof} 
The geodesic equation in a Riemannian manifold is $\nabla_{\dot{A}_t}\dot{A}_t=0$, we use the expression of the Levi-Civita connection found in Theorem~\ref{thm:levi_civita}.
\end{proof}

A solution to \eqref{eq:geodesics} is not known in closed form, and so we do not have access to the exponential or the logarithmic map in closed form. There are two notable exceptions, corresponding to cases already studied in the literature: when $\eps = 0$, as we recover the Bures-Wasserstein geodesic (Theorem~\ref{thm:Wasserstein_geodesic}), and for $d=1$, where geodesics were already computed explicitly in \cite{lavenant2024riemannian}.

\begin{example}[The non-entropic case]
\label{ex:geodesic_BW}
If $\eps = 0$, take $(A_t)_t$ a geodesic in the Bures-Wasserstein manifold, meaning it solves~\eqref{eq:geodesics} with $\eps = 0$. Then, with $P_t = L_{A_t}^{-1}(\dot{A}_t)$, meaning $\dot{A}_t = P_t A_t + A_t P_t$, differentiating this equation and using~\eqref{eq:geodesics} we obtain 
\begin{equation*}
2 P_t A_t P_t = \ddot{A_t} = \dot{P}_t A_t + P_t \dot{A_t} + \dot{A}_t P_t + A_t \dot{P}_t =P_t^2A_t+2P_tA_tP_t+A_tP_t^2+\dot{P}_tA_t+A_t\dot{P}_t
\end{equation*}
After simplification (applying $L_{A_t}^{-1}$) we obtain the Riccati equation $\dot{P}_t + P_t^2 = 0$. This equation can be solved explicitly, giving $P_t= P_0 (\id+t P_0)^{-1}$. We obtain $A_t$ by integrating $\dot{A}_t = P_t A_t + A_t P_t$:
\begin{equation*}
A_t=(\id + t P_0)A_0(\id+tP_0),
\end{equation*}
which is indeed of the same form as the minimizing geodesics recalled in Theorem~\ref{thm:Wasserstein_geodesic}. 
\end{example}

\begin{example}[The one-dimensional case and the co-diagonalizable case]
Unsurprisingly, in one dimension the geodesics can be computed explicitly and it was already done in \cite[Thm.~6.2]{lavenant2024riemannian}. We call $F : \R \to \R$ an antiderivative of the function $x \mapsto (1+x^2)^{-1/4}$. Using that $g^\eps_{A_t}(\dot{A}_t,\dot{A}_t)$ is constant in time, we find that the geodesic joining $A \in \R = \mathbf{S}^1$ to $B \in \R = \mathbf{S}^1$ from $t = 0$ to $t=1$ is given by 
\begin{equation}
\label{eq:formula_1d}
A_t = \eps F^{-1} \left[ (1-t) F \left( \frac{A}{\eps} \right) + t F \left( \frac{B}{\eps} \right) \right].
\end{equation}
This formula still makes sense if $A,B \in \sym$ with $d \geq 1$ simply by extending $F$ to symmetric matrices in the canonical way (Appendix~\ref{sec:matrix_calculus}). If $A$ and $B$ are co-diagonalizable, then $A_t$ in~\eqref{eq:formula_1d} is also diagonalizable in the same basis, thus by virtue of the one-dimensional case we deduce that~\eqref{eq:formula_1d} is a solution to the geodesic equation~\eqref{eq:geodesics}. Interestingly, and as confirmed by Theorem~\ref{thm:completness} below, the geodesic can be extended for all time $t \in \R$ as the function $F$ is a bijection from $\R$ to $\R$.
\end{example}

\begin{figure}[tbp]
  \centering
  \resizebox{\linewidth}{!}{{\sffamily\sansmath\input{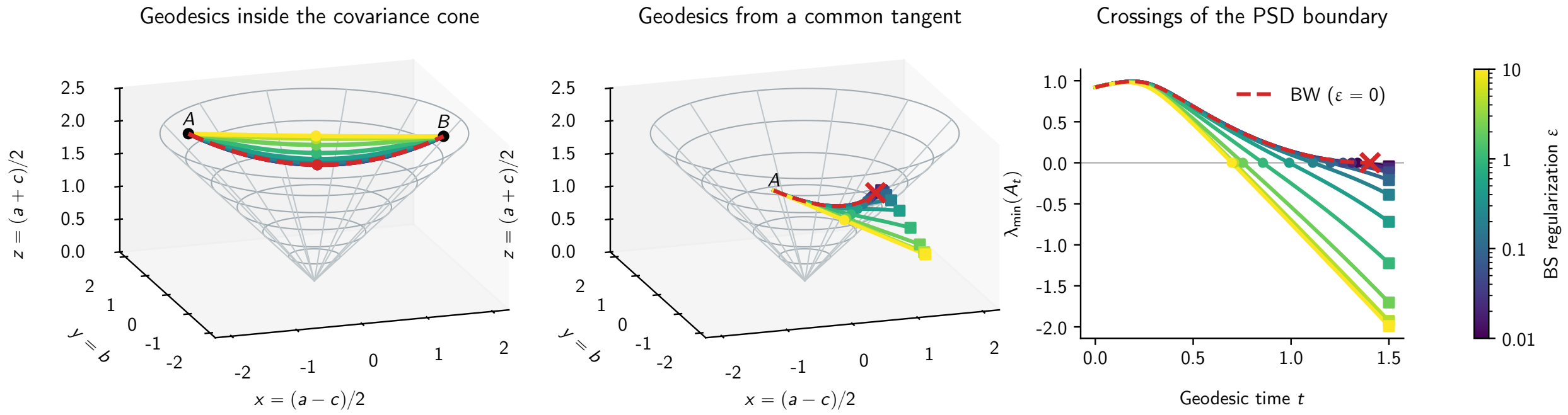}}}
  \caption{Geodesics for $2\times2$ symmetric matrices, the boundary of the positive semidefinite cone is shown in grey. Left: geodesics joining $A, B \in \spd$, the dot marks the midpoint. Center: geodesics emanating from a common base point $A \in \spd$ along the exponential map, dots indicate hitting the cone boundary and squares show endpoints. Right: corresponding smallest eigenvalues. Colors indicate $\eps>0$, the Bures--Wasserstein geodesic (red) cannot be extended once it hits the boundary, shown as a red cross.}
  \label{fig:bs-geodesics}
\end{figure}

\begin{figure}
  \centering
  \resizebox{0.5\linewidth}{!}{{\sffamily\sansmath\input{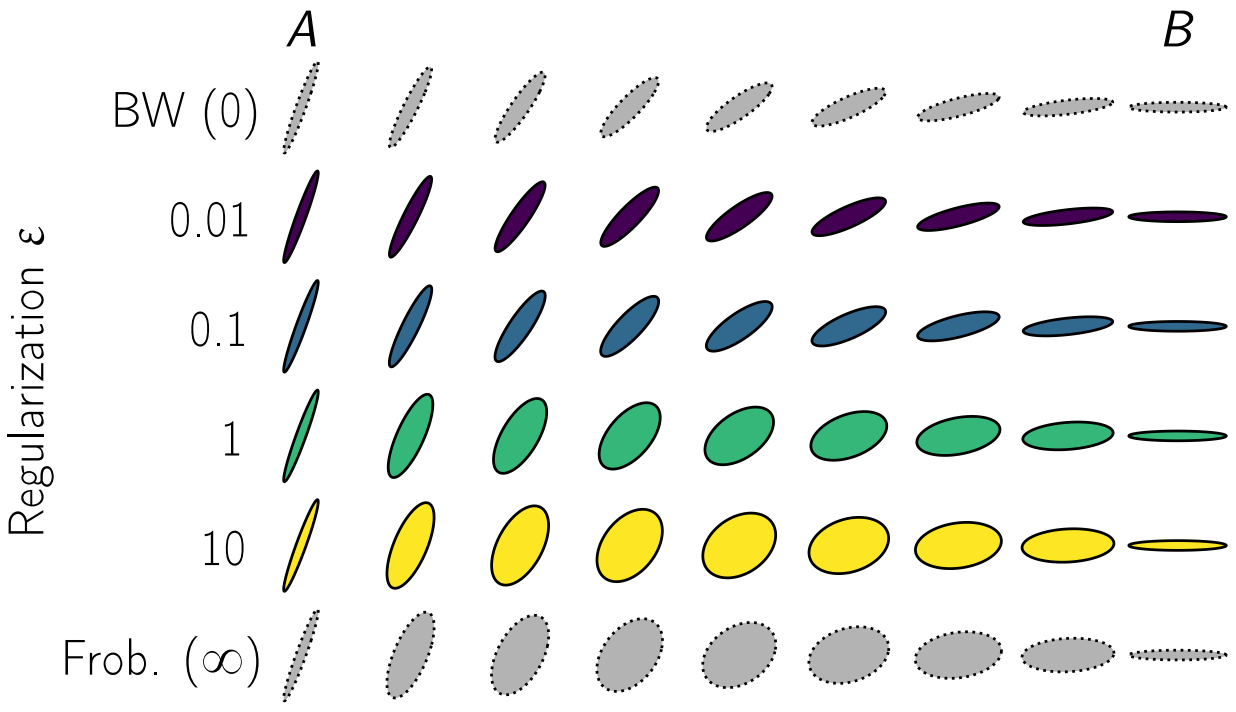}}}
  \caption{Covariances illustrated as ellipses uniformly spaced along the geodesic $A$ to $B$, for varying $\varepsilon$, including Bures--Wasserstein ($\eps=0$) and Frobenius ($\eps\to\infty$) as limiting cases.}
  \label{fig:bs-geodesic-ellipses}
\end{figure}

Beyond these examples, we can also solve~\eqref{eq:geodesics} numerically. Figure~\ref{fig:bs-geodesics} illustrates the distinction between joining two given covariances by a geodesic and continuing a geodesic from a given initial velocity via the exponential map. For the former, we solve \eqref{eq:geodesics} with endpoint boundary conditions at $t = 0, 1$, and for the latter \eqref{eq:geodesics} is numerically integrated \eqref{eq:geodesics} given the base point and initial velocity.
Figure~\ref{fig:bs-geodesic-ellipses} shows the fixed-endpoint paths from Figure~\ref{fig:bs-geodesics} as ellipses: at each time we draw the image of the unit circle under the positive square root of the covariance. The endpoints are identical across rows, but the intermediate ellipses become rounder with increasing regularization in this example.

We write $\dbse$ for the Bures-Sinkhorn distance, that is, the Riemannian distance as in~\eqref{eq:def_Riemann_distance} in the Bures-Sinkhorn manifold $(\sym,g^\eps)$. As $S_\eps$ is not the square of a distance \cite[Sec.~7]{lavenant2024riemannian} while $\dbse$ is by definition a distance, we have generically 
\begin{equation*}
S_\eps(\caln(0,A),\caln(0,B)) \neq \dbse^2(A,B), 
\end{equation*}
in contrast to the Bures-Wasserstein case~\eqref{eq:dbw_w2}, where these quantities coincide.

% \begin{wrapfigure}{r}{0.3675\textwidth}
%   \centering
%   \resizebox{\linewidth}{!}{\inputplot{figures/geodesic_ellipses.pgf}}
%   \caption{Covariances illustrated as ellipses uniformly spaced along the geodesic $A$ to $B$, for varying $\varepsilon$, including Bures--Wasserstein ($\eps=0$) and Frobenius ($\eps\to\infty$) as limiting cases.}
%   \label{fig:bs-geodesic-ellipses}
% \end{wrapfigure}

\begin{theorem}
\label{thm:completness}
The Bures-Sinkhorn manifold $(\sym,g^\eps)$ is complete.
\end{theorem}

\noindent Equivalently, by the Hopf-Rinow theorem, $(\sym,\dbse)$ is a complete metric space. Note that this result emphasizes why it is reasonable to extend the metric tensor $g^\eps$, \emph{a priori} only defined on $\spd$ (Theorem~\ref{thm:BS_metric}), to $\sym$: the Bures-Sinkhorn manifold becomes boundaryless and complete. 

\begin{proof}
We only need to prove that maximal solutions to the geodesic equation~\eqref{eq:geodesics} are defined globally. Let us take $(A_t)_{t}$ such a maximal solution. Then the speed squared $g^\eps_{A_t}(\dot{A}_t,\dot{A}_t)$ is conserved. Writing $P_t = L_{A_t^\eps}^{-1}(\dot{A}_t)$, we have $g^\eps_{A_t}(\dot{A}_t,\dot{A}_t)=\tr(P_tA_t^\eps P_t)$ which is constant in time, let us call $C$ this constant. Using that $A_t^\eps \succeq \eps \id$, we obtain 
\begin{equation*}
\| P_t\|^2 = \tr(P_t^2)\leq\frac{C}{\eps}.
\end{equation*}
Using on the other hand $\dot{A}_t = L_{A^\eps_t}(P_t) = A^\eps_t P_t + P_t A^\eps_t$, and that $A^\eps_t \preceq (\lambda_{\text{max}}(|A_t|) + \eps) \id$, we have
\begin{equation*}
\norm{\dot{A}_t}\leq\norm{A_t^\eps P_t+P_t A_t^\eps} \leq 2 \sqrt{\tr(P_t (A^\eps_t)^2 P_t)} \leq 2 \norm{P_t} (\lambda_{\text{max}}(|A_t|) + \eps)  \leq 2 \sqrt{\frac{C}{\eps}} (\| A_t \| + \eps).
\end{equation*}
The right hand side grows linearly with $\| A_t \|$ so a direct application of Gronwall yields that $\| A_t \|$ stays bounded if $t$ stays bounded, yielding global existence.
\end{proof}

\noindent Reassuringly, the proof breaks when $\eps = 0$, and indeed we know that the Bures-Wasserstein manifold is not complete.

\subsection{Geodesic convexity of the set of positive matrices}

Our choice to extend the Bures-Sinkhorn metric tensor to the whole space $\sym$ instead of just $\spd$ was first of analytic convenience: the formula just made sense for all symmetric matrices. It is nevertheless natural to ask whether the set $\spd$ is geodesically convex: we answer this question affirmatively. We recall that a subset $\mathcal{S}$ of a manifold is said to be geodesically convex if, for every $A,B \in \mathcal{S}$, all minimizing geodesics joining $A$ to $B$ stay inside $\mathcal{S}$.

\begin{theorem}
\label{thm:convexity_S++}
For $\eps > 0$, $\symp$ and $\spd$ are geodesically convex subsets of the Bures-Sinkhorn manifold. 
\end{theorem}

\noindent To prove the theorem we introduce smooth maps which push matrices towards $\symp$ and decrease the Bures-Sinkhorn distance. They should be thought of as approximations of the (flat) projection onto $\symp$, which is not of class $C^1$.  

\begin{prop}
\label{prop:f_contraction_local}
Let $f : \R \to \R$ be of class $C^1$ a non-decreasing convex function such that $f(x) = x$ for $x \geq 0$ and $f'(x) \in (0,1)$ for $x < 0$. Calling still $f$ the canonical extension of $f$ to $\sym$ (Appendix~\ref{sec:matrix_calculus}), we have for any $A,M \in \sym$,
\begin{equation*}
g^\eps_{f(A)}(D f(A)[M],D f(A)[M]) \leq g^\eps_A(M,M),
\end{equation*}
with equality if and only if the range of $M$ is included in the non-negative eigenspace of $A$.
\end{prop}

\begin{proof}
Without loss of generality we assume that $A$ is diagonal, we write $a_1, a_2, \ldots, a_d$ for the diagonal coefficients and $M_{ij}$ for the coefficients of $M$. Using Proposition~\ref{prop:Daleckii–Krein} to compute the differential of $f$, we arrive at the expressions
\begin{align*}
g^\eps_A(M,M) & = \sum_{i,j=1}^d \frac{M_{ij}^2}{2(\sqrt{a_i^2 + \eps^2} + \sqrt{a_j^2 + \eps^2})}, \\
g^\eps_{f(A)}(D f(A)[M],D f(A)[M]) & = \sum_{i,j=1}^d \frac{M_{ij}^2}{2(\sqrt{f(a_i)^2 + \eps^2} + \sqrt{f(a_j)^2 + \eps^2})} \left( \frac{f(a_i)- f(a_j)}{a_i - a_j} \right)^2, 
\end{align*}
with the slope of $f$ being understood as its derivative when $a_i = a_j$. 
Thus to prove the inequality it is sufficient to prove it for any term $i,j$ in the sum. That is, renaming $a := a_i$ and $b := a_j$ for simplicity, we want to prove that for every $a,b \in \R$, 
\begin{equation}
\label{eq:zz_to_prove_differential}
\left( \frac{f(a)- f(b)}{a - b} \right)^2 \leq \frac{\sqrt{f(a)^2 + \eps^2} + \sqrt{f(b)^2 + \eps^2}}{\sqrt{a^2 + \eps^2} + \sqrt{b^2 + \eps^2}}
\end{equation}
with equality if and only if $a,b \geq 0$. We split the analysis depending on the signs of $a,b$. 

\emph{1st case: $a,b \geq 0$}. Of course there is equality if $a,b \geq 0$ as $f(a) = a$ and $f(b)=b$ in this case, both sides are equal to $1$. 

\emph{2nd case: $a,b < 0$}. We call $s = (f(a) - f(b))/(a-b)$, we have $0 < s < 1$. As $f(0) = 0$, by convexity $|f(a)| \geq s|a|$ and $|f(b)| > s|b|$. Thus we have $\sqrt{f(a)^2 + \eps^2} \geq s \sqrt{a^2 + \eps^2}$ and $\sqrt{f(b)^2 + \eps^2} \geq s \sqrt{b^2 + \eps^2}$. Summing the two we get that the right-hand side of~\eqref{eq:zz_to_prove_differential} is larger than $s$, thus strictly larger than $s^2$. 

\emph{3rd case $a \geq 0$ and $b < 0$.} Again we write $s = (f(a) - f(b))/(a-b)$. In this case $f(a) = a$, while $b < f(b) < 0$ thus $0 < f(b)^2 < b^2$. Thus the right hand side of~\eqref{eq:zz_to_prove_differential} is 
\begin{equation*}
\frac{\sqrt{a^2 + \eps^2} + \sqrt{f(b)^2 + \eps^2}}{\sqrt{a^2 + \eps^2} + \sqrt{b^2 + \eps^2}} = 1 - \frac{\sqrt{b^2 + \eps^2} - \sqrt{f(b)^2 + \eps^2}}{\sqrt{a^2 + \eps^2} + \sqrt{b^2 + \eps^2}} \geq 1 - \frac{|b - f(b)|}{a-b} =s,
\end{equation*}
where, for the inequality, we used that $x \mapsto \sqrt{x^2 + \eps^2}$ is $1$-Lipschitz (at the numerator) and larger than the identity map (at the denominator). Again the right-hand side of~\eqref{eq:zz_to_prove_differential} is larger than $s$, thus strictly larger than $s^2$.
\end{proof}

\begin{proof}[Proof of Theorem~\ref{thm:convexity_S++}]
\emph{The case of $\symp$}. We consider $A,B \in \symp$ and $(P_t)_{t \in [0,1]}$ a minimizing geodesic between them. We take $f$ as in the statement of Proposition~\ref{prop:f_contraction_local} and consider $Q_t = f(P_t)$. As $f$ is the identity map on $\symp$, $(Q_t)_t$ also connects $A$ to $B$, and the inequality of the proposition gives $g^\eps_{Q_t}(\dot{Q}_t,\dot{Q}_t) \leq g^\eps_{P_t}(\dot{P}_t,\dot{P}_t)$. Recalling that a minimizing geodesic is a minimizer in~\eqref{eq:def_Riemann_distance}, we deduce that $(Q_t)_{t \in [0,1]}$ is also a minimizing geodesic and moreover there must be equality everywhere in the inequality, meaning that the range of $\dot{P}_t$ is always included in the non-negative eigenspace of $P_t$. This easily imply that $P_t$ stays always in $\symp$. Indeed, with $h(x) = \max(-x,0)^2$ extended to $\sym$, we have $P_t \in \symp$ if and only if $\tr(h(P_t)) = 0$. But if we differentiate the latter in time, using Proposition~\ref{prop:Daleckii–Krein} and the condition on the range of $\dot{P}_t$, we find that the derivative vanishes and thus $\tr(h(P_t)) = \tr(h(A)) = 0$ for all $t$.

\emph{The case of $\spd$.} It is because the interior of geodesically convex set is geodesically convex, see e.g.~\cite[Lem.~8.6]{CheegerEbin2008} for a local statement. A direct simple argument would be the following. Take $(P_t)_{t \in [0,1]}$ a minimizing geodesic joining $A,B \in \spd$, we already know that $P_t \in \symp$ for all $t$, we assume by contradiction that $P_{s} \in \symp \setminus \spd$ for some $s \in (0,1)$. Up to shrinking the time interval, we can assume that $(A,B)$ is not on the cut-locus. Thus for $M$ in a neighborhood of $\log_A(B) \in \sym$, the curve $t \mapsto \exp_A(t M)$ is the unique minimizing geodesic between its endpoints, which are in $\spd$. But not all $\exp_A(s M)$ are in $\symp$ for $M$ close to $\log_A(B)$, as $\exp_A(s \log_A(B)) \in \symp \setminus \spd$ and the exponential map is locally a diffeomorphism.    
\end{proof}

\begin{remark}
If $f$ is as in Proposition~\ref{prop:f_contraction_local}, then by integrating the inequality over a geodesic joining two matrices we obtain that $f : \sym \to \sym$ is non-expansive for $\dbse$. If $\Pi$ is the flat projection onto $\symp$, meaning $\Pi(A) = f(A)$ with $f(x) = \max(x,0)$, then $\Pi$ is also non-expansive for $\dbse$: we simply approximate the positive part with a smooth sequence of functions all satisfying the assumptions of Proposition~\ref{prop:f_contraction_local}. Note that $\Pi$ is $1$-Lipschitz for the flat distance on matrices, as the projection on a convex set in a Hilbert space. 
\end{remark}

\section{Gradient and Hessians in the Bures-Sinkhorn manifold}
\label{sec:gradient_hessians}

In view of studying gradient flows in the Bures-Sinkhorn manifold, we want to take gradients of real-valued functions defined on $\sym$ (to define gradient flows) and we are also interested in Hessians (to study convexity).
In this section $f : U \subseteq \sym \to \R$ is a smooth function defined on an open set of the Bures-Sinkhorn manifold. We recall that $Df(A)[M] \in \R$ is the directional derivative of $f$ in the direction $M$ at $A$, we write $Df(A) \in \sym$ such that $Df(A)[M] = \langle Df(A),M \rangle$ the gradient in the flat geometry of $\sym$. In Riemannian geometry, the gradient $\grad_g f$ is rather defined by $Df (A)[M] = g_A(\grad_g f(A), M)$. On the other hand, $D^2 f(A)[M,N]$ is the second directional derivative along the directions $M,N \in \sym$. In Riemannian geometry the Hessian $\hess_g f$ is rather defined in terms of the Levi-Civita connection as $\hess_gf[X,Y]=g(\nabla_X(\grad_g f),Y)$.  

In this section, after writing these formulas in the Bures-Sinkhorn case, we focus on the two canonical examples of functionals: the differential entropy, and potential energies.

\subsection{Formulas for gradient and Hessians}

We start by instantiating the formula for the gradient and the Hessians in the Bures-Sinkhorn geometry. While the former only needs the metric tensor, the latter also uses our computation of the Levi-Civita connection. For simplicity we write $\grad_\eps$ and $\hess_\eps$ instead of $\grad_{g^\eps}$ and $\hess_{g^\eps}$. The notations for directional derivatives can be found in Section~\ref{subsec:notation}. 

\begin{theorem}
\label{thm:gradient_hessian}
Let $f : U \subseteq \sym \to \R$ a smooth function. Then, for any $\eps \geq 0$, $A \in U$ and $M \in \sym$,
\begin{align}
\label{eq:BS_gradient}
\grad_\eps f(A) & = 2 L_{A^\eps}(Df(A)), \\
\label{eq:BS_hessian}
\hess_\eps f(A)[M,M] & =  D^2f(A)[M,M]+2Df(A)[L_{A^\eps}^{-1}(M)AL_{A^\eps}^{-1}(M)].
\end{align}
\end{theorem}

\begin{proof}
For the gradient we simply use the definition $g_\eps(\grad_\eps f(A), M) = D f(A)[M] = \langle Df(A),M \rangle$. As $g_\eps(\grad_\eps f(A), M) = \frac{1}{2} \langle L_{A^\eps}^{-1}( \grad_\eps f(A) ), M \rangle$, we obtain $L_{A^\eps}^{-1}( \grad_\eps f(A) ) = 2 Df(A)$. 

For the Hessian we use the formula $\hess _gf[X,Y]=D^2f[X,Y]-Df[\nabla_XY]$ for any vector fields $X,Y$ on a manifold $(\calm,g)$ (see for instance \cite[Chapter 3]{Udriste2010}). We apply it to the constant vector field $X = Y \equiv M$. The result follows from the expression of the Levi-Civita connection, see Theorem~\ref{thm:levi_civita}. 
\end{proof}

\subsection{The differential entropy}
\label{sec:diff_entropy}

For $\rho  :\R^d \to \R$ a probability density, its (negative) differential entropy is $\int \rho(x) \log \rho(x) \diff x$. When $\rho$ is the density of $\caln(0,A)$ a normal distribution with covariance $A$ we obtain the formula 
\begin{equation*}
\calh(A) := -\frac{d}{2} \log(2 \pi e) - \frac{1}{2} \log \det(A), 
\end{equation*}
with domain of definition $\spd$.
This quantity is central in optimal transport and is convex along Wasserstein geodesics \cite[Chap.~16 \& 17]{Villani2009}, as a consequence $\calh$ is geodesically convex in the Bures-Wasserstein manifold. We prove that it is still the case in the Bures-Sinkhorn manifold, starting with the explicit expressions of the gradient and Hessians in this case. 

\begin{prop}
\label{prop:gradient_hessian_entropy}
The function $\calh$ is of class $C^\infty$ on $\spd$. If $A \in \spd$ and $M \in \sym$ then 
\begin{align*}
\grad_\eps \calh(A) & =  - L_{A^\eps}(A^{-1}) = - 2 (\id + \eps^2 A^{-2})^{1/2}, \\
\hess_\eps \calh(A)[M,M] & = \frac{1}{2} \tr(A^{-1} M A^{-1} M) - \tr( A^{-1} L^{-1}_{A^\eps}(M) A L^{-1}_{A^\eps}(M)).
\end{align*}
In particular, $\calh$ is geodesically convex over the set $\spd$ and we have the bound, for $A \in \spd$,
\begin{equation}
\label{eq:bound_hessian_entropy}
\frac{\lambda_{\max}(A)^2+2\eps^2}{\lambda_{\max}(A)^2\sqrt{\lambda_{\max}(A)^2+\eps^2}}\ \cdot g^\eps \leq \hess_\eps \calh(A) \leq \frac{\lambda_{\min}(A)^2+2\eps^2}{\lambda_{\min}(A)^2\sqrt{\lambda_{\min}(A)^2+\eps^2}}\ \cdot g^\eps,
\end{equation}
with equality if $A$ is a scalar multiple of the identity matrix.
\end{prop}

\begin{proof}
Elementary calculus on $\spd$ (e.g. writing $\log \det(A) = \tr(f(A))$ with $f(x) = \log(x)$ and using Proposition~\ref{prop:Daleckii–Krein}) yields
\begin{equation*}
D \calh(A) = - \frac{1}{2} A^{-1}, \qquad D^2 \calh(A)[M,M] = \frac{1}{2} \tr(A^{-1} M A^{-1} M) 
%= \frac{1}{2} \| A^{-1/2} M A^{-1/2} \|^2.
\end{equation*}
The formula for the gradient follows from~\eqref{eq:BS_gradient} and $A^\eps A^{-1} = A^{-1}  A^\eps = (\id + \eps^2 A^{-2})^{1/2}$. For the Hessian, following~\eqref{eq:BS_hessian}, 
\begin{align*}
\hess_\eps \calh(A)[M,M] & = \frac{1}{2} \tr(A^{-1} M A^{-1} M)  - \langle A^{-1}, L^{-1}_{A^\eps}(M) A L^{-1}_{A^\eps}(M)  \rangle \\
&=   \frac{1}{2} \tr(A^{-1} M A^{-1} M) - \tr( A^{-1} L^{-1}_{A^\eps}(M) A L^{-1}_{A^\eps}(M)). 
\end{align*}

Then we prove~\eqref{eq:bound_hessian_entropy}. Using the identities $M=A^\eps L_{A^\eps}^{-1}(M)+L_{A^\eps}^{-1}(M)A^\eps$, $(A^\eps)^2-A^2=\eps^2 \id$ and the cyclicity of the trace,
\begin{align*}
    \hess_{g^\eps}\calh(A)[M,M]& =\tr(A^{-1}A^\eps L_{A^\eps}^{-1}(M)A^{-1}A^\eps L_{A^\eps}^{-1}(M))+\eps^2\tr(A^{-1}L_{A^\eps}^{-1}(M)A^{-1}L_{A^\eps}^{-1}(M)). \\
    & = \| (\id + \eps^2 A^{-2})^{1/4} L_{A^\eps}^{-1}(M)  (\id + \eps^2 A^{-2})^{1/4}  \|^2 + \eps^2 \| A^{-1/2} L_{A^\eps}^{-1}(M) A^{-1/2} \|^2.
\end{align*}
In the second equality we used that $\tr(P L_{A^\eps}^{-1}(M) P L_{A^\eps}^{-1}(M)) = \| P^{1/2} L_{A^\eps}^{-1}(M) P^{1/2} \|^2$ with $P = A^{-1} A^\eps = (\id + \eps^2 A^{-2})^{1/2}$ or $P = A^{-1}$.
From the elementary bounds $\lambda_{\min}(A) \id \preceq A \preceq  \lambda_{\max}(A) \id$,
\begin{equation*}
     \frac{\lambda_{\max}(A)^2+2\eps^2}{\lambda_{\max}(A)^2} \| L_{A^\eps}^{-1}(M) \|^2 \leq \hess_{g^\eps}\calh(A)[M,M]\leq \frac{\lambda_{\min}(A)^2+2\eps^2}{\lambda_{\min}(A)^2}\| L_{A^\eps}^{-1}(M) \|^2.
\end{equation*}
Eventually we use the estimate
\begin{equation*}
\label{eq:estimation_flat_curved}
\frac{1}{\lambda_\text{max}(A^\eps)} g^\eps_A(M,M) \leq  \| L_{A^\eps}^{-1}(M) \|^2 \leq \frac{1}{\lambda_\text{min}(A^\eps)} g^\eps_A(M,M),
\end{equation*}
to transform $\| L_{A^\eps}^{-1}(M) \|^2$ into $g^\eps_A(M,M)$, up to another multiplicative constant and obtain~\eqref{eq:bound_hessian_entropy}. This estimate holds as $\frac{1}{2 \lambda_\text{max}(A^\eps)} \id \preceq L^{-1}_{A^\eps} \preceq \frac{1}{2 \lambda_\text{min}(A^\eps)} \id$ on the space of symmetric operators over $\sym$. The geodesic convexity follows as the left hand side is non-negative. 
\end{proof}

\subsection{Potential energies}

Another canonical class of energies on the Wasserstein space is the following: with $V : \R^d \to \R$ bounded from below, $\mu \mapsto \int V \, \diff \mu$ defines a function from the space of probability distributions onto $\R$, possibly allowing for the value $+ \infty$. In our context, we define, for $V : \R^d \to \R$ such that $V, \nabla V$ and $\nabla^2 V$ have subexponential growth,
\begin{equation*}
\calf_V(A) = \E_{x \sim \caln(0, A)}[V(x)], \qquad A \in \symp.  
\end{equation*}
Note that we rather use probabilistic notations which is slightly less cumbersome.

\begin{prop}
\label{prop:gradient_hessian_potential}
There holds for $A \in \spd$ and $M \in \sym$, with $\mu_A = \caln(0,A)$,  
\begin{align*}
\grad_\eps \calf_V(A) & = L_{A^\eps}( \E_{x \sim \mu_A} [ \nabla^2 V(x)]),  \\
\hess_\eps \calf_V(A) [M,M] &  = \E_{x \sim \mu_A}[\langle L_A^{-1}(M) x , \nabla^2V(x) L_A^{-1}(M) x  \rangle] \\ 
& \hspace{-20pt} + \E_{x \sim \mu_A} [ \tr(\nabla^2 V(x)  L_{A^\eps}^{-1}(M) A  L_{A^\eps}^{-1}(M) )] -  \E_{x \sim \mu_A} [ \tr(\nabla^2 V(x)  L_{A}^{-1}(M) A  L_{A}^{-1}(M) )].
\end{align*}
\end{prop}

\noindent When $\eps = 0$ the last two terms in the Hessian compensate each other and only the first one is left.

\begin{proof}
With $\mu_A = \caln(0,A)$, the differential (with respect to $A$) of $\mu_A$ actually coincides with $\frac{1}{2} \nabla^2_x \mu_A$ \cite[Eq.~(39)]{lambert2022variational}. Thus, with an integration by parts 
\begin{equation*}
D \calf_V(A) = \frac{1}{2} \E_{x \sim \mu_A} [\nabla^2 V(x)].
\end{equation*}
The result for the gradient follows from~\eqref{eq:BS_gradient}.

For the Hessian, we first derive the equation when $\eps = 0$. Indeed, in this case for fixed $P \in \sym$ the map $t \mapsto A_t = (\id + tP) A(\id + t P)$ is a geodesic in Bures-Wasserstein (Example~\ref{ex:geodesic_BW}), and we can check that $\calf_V(A_t) = \E_{x \sim \mu_A}[V(x + t P x)]$. Differentiating twice along a geodesic gives the Hessian in direction $(\dot{A}_t, \dot{A}_t)$~\cite[Eq.~(14.3)]{Villani2009}, and thus we obtain
\begin{equation*}
\hess_0 \calf_V(A)[L_{A}(P),L_{A}(P)] = \E_{x \sim \mu_A}[\langle P x, \nabla^2V(x) P x  \rangle].
\end{equation*}
This is the expression of the proposition when we choose $P = L_A^{-1}(M)$. On the other hand, in the case $\eps > 0$, from~\eqref{eq:BS_hessian}, we relate the Hessians as 
\begin{multline*}
\hess_\eps \calf_V(A)[M,M] - \hess_0 \calf_V(A)[M,M] \\
= 2 D \calf_V(A) \left[ L_{A^\eps}^{-1}(M) A L_{A^\eps}^{-1}(M) \right] - 2 D \calf_V(A) \left[ L_{A}^{-1}(M) A L_{A}^{-1}(M) \right].
\end{multline*}
Given the explicit expression of $D \calf_V(A)$ we find 
\begin{equation*}
2 D \calf_V(A) \left[ L_{A^\eps}^{-1}(M) A L_{A^\eps}^{-1}(M) \right]  =  \E_{x \sim \mu_A} [ \tr(\nabla^2 V(x)  L_{A^\eps}^{-1}(M) A  L_{A^\eps}^{-1}(M) )] 
\end{equation*}
including when $\eps = 0$. Putting the last three equations together we get the expression of the Hessian.
\end{proof}

Maybe surprisingly, for a convex function $V$ the potential energy $\calf_V$ is not necessarily convex as we show in the next example. On the other hand if $\eps = 0$ then $\calf_V$ is convex in the whole Wasserstein space \cite[Chap.~16 \& 17]{Villani2009}.

\begin{example}[A convex $V$ where $\calf_V$ and $\calh + \calf_V $ are not convex]
\label{ex:non_convex}
Let us restrict to one dimension, we write $a > 0$ for the covariance. In this case $L_{A}$, $L_{A^\eps}$ are multiplication by $2a$ and $2\sqrt{a^2 + \eps^2}$, thus we find after simplifying the expressions of Proposition~\ref{prop:gradient_hessian_entropy} and Proposition~\ref{prop:gradient_hessian_potential}
\begin{equation*}
\hess_\eps(\calh+\calf_V)(a) = \frac{1}{2 a^2} \left( 1 - \frac{a^2}{2(a^2 + \eps^2)} + \frac{\E_{x \sim \mu_a}[x^2 V''(x)]}{2} - \frac{a \eps^2 \E_{x \sim \mu_a}[V''(x)]}{2(a^2 + \eps^2)}  \right). 
\end{equation*}
Then we fix $a=1$. It is easy to find $V : \R \to \R_+$ convex such that $\E_{x \sim \mu_1}[V''(x)] > \E_{x \sim \mu_1}[x^2 V''(x)]$: we can take $V'' \equiv 1$ on $[-1/2,1/2]$, and then $V'' \equiv \delta$ outside of $[-1/2 - \delta,1/2 + \delta]$ for $\delta > 0$ small enough. Rescaling $V$ by $\eps$, we find 
\begin{equation*}
\hess_\eps(\calh+\calf_{\eps V})(1) = \frac{1}{2} \left( 1 - \frac{1}{2(1 + \eps^2)} + \frac{ \eps  \E_{x \sim \mu_1}[x^2 V''(x)]}{2 } - \frac{ \eps^3  \E_{x \sim \mu_1}[V''(x)]}{2 (1 + \eps^2)}  \right) 
\end{equation*}
In the limit $\eps \to + \infty$ we find a negative Hessian, thus $\calh+\calf_{\eps V}$ cannot be geodesically convex, a fortiori $\calf_{V}$ is not geodesically convex. In this example $V''$ is uniformly strictly positive, so $e^{-V}$ and $e^{- \eps V}$ are integrable over $\R$.    
\end{example}

\noindent On the contrary, a case where we can guarantee geodesic convexity is the one of quadratic potentials.

\begin{example}[Quadratic potential]
In this example we fix $B \in \sym$ and the potential $V(x) = \frac{1}{2} \langle x, Bx \rangle$. In this particular case $\calf_V(A) = \frac{1}{2} \langle A,B \rangle$, meaning the function can be extended to the whole space $\sym$. As $D \calf_V \equiv \frac{1}{2} B$ and $D^2 \calf_V \equiv 0$, we easily find 
\begin{equation*}
\grad_\eps \calf_V(A)  = L_{A^\eps}(B), \qquad \hess_\eps \calf_V(A)[M,M]   = \tr(B L_{A^\eps}^{-1}(M) A L_{A^\eps}^{-1}(M) ).
\end{equation*}
In particular if $B \in \symp$ then $\hess_\eps \calf_V(A)[M,M] = \| B^{1/2} L_{A^\eps}^{-1}(M) A^{1/2} \|^2 \geq 0$ (which can be checked by invariance of the trace under cyclical permutations), thus $\calf_V$ is geodesically convex over $\symp$.
\end{example}

\section{Application to Gaussian variational inference}
\label{sec:Variational_inference}

In this section, we fix $V : \R^d \to \R$ of class $C^2$ such that $e^{-V}$ is integrable, and write $\pi$ for the probability measure with density proportional to $e^{-V}$, 
\begin{equation*}
\pi(x) \: \diff x := \frac{e^{-V(x)}}{Z} \: \diff x, \qquad Z := \int e^{-V(x)} \: \diff x.
\end{equation*}
As above we assume that $V, \nabla V$ and $\nabla^2 V$ have subexponential growth.
We recall that the goal of variational inference \cite{blei2017variational} is to solve the problem 
\begin{equation}
\min_{\mu \in \mathcal{P}} \: \KL(\mu|\pi), \label{eq:vi}
\end{equation}
where $\mathcal{P}$ is a (parametric) family of probability measures. One natural strategy to minimize \eqref{eq:vi} is to follow the gradient flow of $\KL(\cdot|\pi)$ within the variational family $\mathcal{P}$; we consider both the Gaussian family and mixtures of Gaussians.

\subsection{The Gaussian case}

Let $\mathcal{P}$ be the family of Gaussian measures endowed with the Bures-Sinkhorn metric. To minimize $\KL(\cdot|\pi)$ we simply follow its gradient flow in the space $\mathcal{P}$. In our geometric study above we restricted to centered Gaussians, in practice it is also important to evolve the mean. Our manifold is thus $\R^d \times \spd$, on which we consider the metric
\begin{equation*}
\bar{g}^\eps_{(m,A)}((h,M),(k,N)) := h \cdot k + g^\eps_A(M,N),
\end{equation*}
which is consistent with the Pythagorean identity~\eqref{eq:pythagore_sinkhorn} for the Sinkhorn divergence. The energy that we consider is
\begin{equation*}
\calf(m,A) := \KL(\caln(m,A)|\pi) = \calh(A) + \E_{x \sim \caln(m,A)}[V(x)] + \log Z,
\end{equation*}
Here $\calh$ is the differential entropy (see Section~\ref{sec:diff_entropy}) while $Z$ is only a normalizing constant which plays no role in the optimization. Importantly, while $\calf$ is geodesically convex in the Bures-Wasserstein manifold as soon as $V$ is convex, when $\eps > 0$ it may not hold due to possible nonconvexity of the potential term (see Example~\ref{ex:non_convex}). 

\begin{prop}
The gradient flow of $\calf$ in the manifold $(\R^d \times \spd,\bar{g}^\eps)$ is the system
\begin{equation}
\label{eq:GF BS}
\begin{cases}
\dot{m}_t&=-\E_{\caln(m_t,A_t)}[\nabla V]\\
\dot{A}_t&=2\left(\id+\eps^2A_t^{-2}\right)^{1/2}-\left(A_t^2+\eps^2 \id \right)^{1/2}\E_{\caln(m_t,A_t)}[\nabla^2V]-\E_{\caln(m_t,A_t)}[\nabla^2V]\left(A_t^2+\eps^2 \id\right)^{1/2}.
\end{cases}
\end{equation}
\end{prop}

\begin{proof}
To compute the gradient along the mean $m$, we need to differentiate $m \mapsto \E_{\caln(0,A)}[V(\cdot + m)]$, whose gradient is $\E_{\caln(m,A)}[\nabla V]$.
To compute the gradient along the covariance, note that it corresponds to differentiating the function $A \mapsto \calh(A) + \calf_{V(\cdot + m_t)}(A)$. We can use the formulas of Propositions~\ref{prop:gradient_hessian_entropy} and~\ref{prop:gradient_hessian_potential}. The conclusion follows as the metric decouples the gradient in the mean $m$ and the covariance $A$. 
\end{proof}

\noindent As with any gradient flow, a solution to~\eqref{eq:GF BS} satisfies the dissipation identity 
\begin{equation}
\label{eq:energy_dissipation}
\frac{\diff}{\diff t} \calf(m_t,A_t) = -\| (\dot{m}_t,\dot{A}_t) \|^2_{\bar{g}^\eps_{(m_t,A_t)}} = -\| \grad_{\bar{g}^\eps} \calf(m_t,A_t)\|^2_{\bar{g}^\eps_{(m_t,A_t)}} \leq 0.  
\end{equation}
The well-posedness of the gradient flow equation follows easily by standard ODE theory.

\begin{prop}
If $(m_0,A_0) \in \R^d \times \spd$, the solution to~\eqref{eq:GF BS} is defined for all $t \geq 0$.
\end{prop}

\begin{proof}
From the dissipation of energy~\eqref{eq:energy_dissipation} the solution stays in a sublevel set of $\calf$. The latter are compact subsets of $\R^d \times \spd$ (Lemma~\ref{lm:KL_compact_sublevel}), and the vector field in the ODE is of class $C^\infty$ over $\R^d \times \spd$. The result follows by standard ODE theory. 
\end{proof}

An interesting case is when $V$ is strictly convex (equivalently $\pi$ is strictly log-concave), or even $\alpha$-convex with $\alpha > 0$, meaning $\nabla^2 V \succeq \alpha \id$. Indeed in this case $\KL( \cdot |\pi)$ is strictly geodesically convex in the Bures-Wasserstein manifold, which justifies the existence of a unique Gaussian measure minimizing $\KL(\cdot | \pi)$. This is the Gaussian approximation of $\pi$, we write it $\caln(\hat{m},\hat{A})$. In the Bures-Wasserstein manifold there is exponential convergence of the gradient flow thanks to geodesic convexity \cite{lambert2022variational}. Even in the absence of convexity, we prove that exponential convergence still holds in the Bures-Sinkhorn manifold.

\begin{theorem}
\label{thm:GF_exponential_convergence}
Assume that $V$ is $\alpha$-convex on $\R^d$ with $\alpha > 0$. If $(m_t,A_t)$ is a solution to \eqref{eq:GF BS} then for all $t\geq 0$,
\begin{equation}\label{eq:exp_kl2}
    \calf(m_t,A_t) - \calf(\hat{m},\hat{A}) \leq e^{-2 \alpha t} (\calf(m_0,A_0) - \calf(\hat{m},\hat{A}) ).
\end{equation}
\end{theorem}

Rather than relying on geodesic convexity which may not hold, we prove that $\calf$ satisfies a Polyak-Łojasiewicz inequality with the same constant as in the case $\eps = 0$. This is indeed a consequence of the following result.  

\begin{lemma}
\label{lem:inequality_gradient}
Let $f: U \subseteq \spd\to \R$ a smooth function with $U$ open. Then, for all $A\in U$, 
\begin{equation*}
\norm{\grad_{\eps}f(A)}_{g^\eps(A)}\geq \left(1+\frac{\eps^2}{\lambda_{\max}(A^2)}\right)^{1/4}\norm{\grad_{0}f(A)}_{g^0(A)}\geq\norm{\grad_{0}f(A)}_{g^0(A)},
\end{equation*}
and the first inequality is an equality if $A$ is a scalar multiple of the identity matrix.
\end{lemma}

\begin{proof}
From the explicit formula for the gradient and the Hessians (Theorem~\ref{thm:gradient_hessian}) and the definition of the metric tensor (Definition~\ref{defn_BS}), we have for any $\eps \geq 0$
\begin{equation*}
\norm{\grad_{\eps}f(A)}_{g^\eps(A)}^2 = 2 \langle L_{A^\eps}(Df(A)), Df(A) \rangle = 4 \tr( A^\eps (Df(A))^2 ). 
\end{equation*}
In particular we obtain $\norm{\grad_{\eps}f(A)}_{g^\eps(A)}^2 - \norm{\grad_{0}f(A)}_{g^0(A)}^2 = 4 \tr( (A^\eps - A) (Df(A))^2 )$.
Using the shortcut $M = Df(A)$, 
\begin{multline*}
4 \tr((A^\eps - A) M^2)  = 4 \tr(  ((\id + \eps^2 A^{-2})^{1/2} - \id) A^{1/2} M^2 A^{1/2}) \\
 \geq 4 \left( \sqrt{1 + \frac{\eps^2}{\lambda_\text{max}(A^2)}} -1 \right) \tr(  A^{1/2} M^2 A^{1/2})  =  \left( \sqrt{1 + \frac{\eps^2}{\lambda_\text{max}(A^2)}} -1 \right) \norm{\grad_{0}f(A)}_{g^0(A)}^2.
\end{multline*}
The first inequality follows, the second follows immediately. 
\end{proof}

\begin{proof}[Proof of Theorem~\ref{thm:GF_exponential_convergence}]
It is known from Otto calculus that the functional $\calf$ is $\alpha$-geodesically convex for $\bar{g}^0$, thus it satisfies a Polyak-Łojasiewicz inequality with constant $\alpha$ \cite[Eq.~(41)]{lambert2022variational}. Specifically, for $A\in\spd$,
\begin{equation*}
    \norm{\grad_{\bar{g}^0} \calf (m,A)}_{\bar{g}^0(m,A)}^2\geq 2 \alpha ( \calf(m,A) - \calf(\hat{m},\hat{A})).
\end{equation*}
From Lemma~\ref{lem:inequality_gradient} and the definition of $\bar{g}^\eps$, the same holds for $\eps > 0$:
\begin{equation*}
\norm{\grad_{\bar{g}^\eps} \calf (m,A)}_{\bar{g}^\eps(m,A)}^2\geq \norm{\grad_{\bar{g}^0} \calf (m,A)}_{\bar{g}^0(m,A)}^2\geq 2 \alpha ( \calf(m,A) - \calf(\hat{m},\hat{A})) 
\end{equation*}
Then, if $(m_t,A_t)$ is a solution to the gradient flow, combining this bound and the energy dissipation~\eqref{eq:energy_dissipation} we have $\frac{\diff}{\diff t} \calf(m_t,A_t) \leq - 2 \alpha (\calf(m_t,A_t) - \calf(\hat{m},\hat{A}))$.
The conclusion follows by Gronwall's inequality.
\end{proof}

\begin{remark}
We actually proved a stronger result. Over a Riemannian manifold $(\calm,g)$, a function $\calf$, minimized at $\hat{x}$, satisfies a Polyak-Łojasiewicz inequality with constant $\kappa$ if $\| \grad_g \calf(x) \|_{g(x)}^2 \geq 2 \kappa (\calf(x) - \calf(\hat{x}))$, and it implies exponential convergence of the gradient flow in function value. Lemma~\ref{lem:inequality_gradient} shows that if $\calf$ satisfies such a Polyak-Łojasiewicz inequality in the Bures-Wasserstein geometry, then it also satisfies it in the Bures-Sinkhorn geometry with the same constant $\kappa$ for any $\eps > 0$. Moreover, the equality case in the lemma shows that, at least uniformly over all matrices, we do not expect the Polyak-Łojasiewicz constant to be improvable.
\end{remark}

\begin{figure}[tbp]
  \centering
  \providecommand{\mathdefault}[1]{#1}% Matplotlib PGF tick labels
  \resizebox{\linewidth}{!}{{\sffamily\sansmath\input{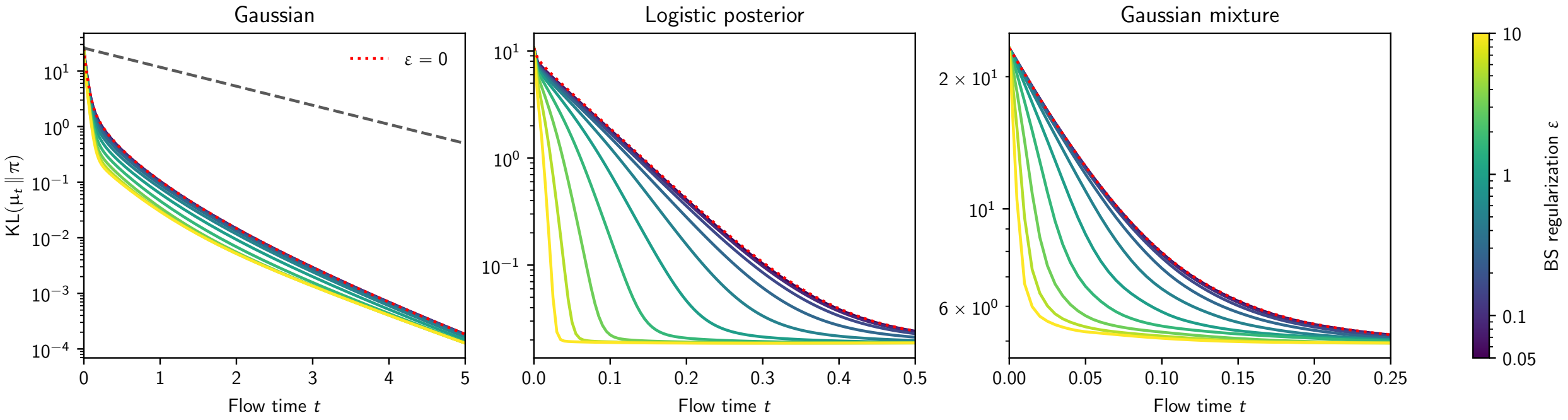}}}
  \caption{Gaussian variational inference in 10D. Each panel shows $\KL(\mu_t|\pi)$ as a function of flow time $t$. Left: Gaussian target, $\mu_0=\caln(\bm{1}/2,A_0)$; the gray dashed line gives~\eqref{eq:exp_kl2}. Center: logistic posterior. Right: two-component Gaussian mixture target. Colors indicate ten logarithmically spaced values of $\eps$ from $0.05$ to $10$; the red dotted curve shows the Bures-Wasserstein flow $\eps=0$.
  }
  \label{fig:gaussian-flow}
\end{figure}

\paragraph{Numerical illustrations.}
We illustrate in Figure~\ref{fig:gaussian-flow} the dynamics of \eqref{eq:GF BS} in the cases where the target distribution $\pi$ is a Gaussian, a logistic posterior, and a Gaussian mixture, respectively. In the former two cases, the target is strongly log-concave and the guarantee of Theorem~\ref{thm:GF_exponential_convergence} applies, the numerical parameters for the variational flows are given in Appendix~\ref{app:numerics}.

The left panel of Figure~\ref{fig:gaussian-flow} uses a 10-dimensional Gaussian target with covariance $C$. The initial covariance $A_0$ is chosen not to commute with $C$, so there is no common eigenbasis in which the covariance flow decouples. The Gaussian expectations are computed exactly: we use the exact mean $m_t=\exp(-tC^{-1})m_0$ and integrate only the covariance equation in~\eqref{eq:GF BS}. The dashed line gives the bound~\eqref{eq:exp_kl2} with $\alpha=1/\lambda_{\max}(C)$.
For the center panel, we adapt the synthetic logistic-regression example of Lambert et al.~\cite[Appendix~I]{lambert2022variational}, replacing the flat prior with a standard Gaussian prior ($\alpha=1$). We initialize at an estimated posterior mean and random covariance. The right panel uses a non-log-concave two-component Gaussian mixture as the target and a single Gaussian approximation initialized at the target mean and identity covariance; the exponential bound does not apply here.
For the two non-Gaussian targets we estimate the expectations in~\eqref{eq:GF BS} with the help of $N=4096$ independent standard Gaussian vectors $(Z_i)_{i=1}^N$, held fixed across time and regularization levels. That is, at each evaluation of~\eqref{eq:GF BS} we factorize the covariance $A_t=L_tL_t^\top$ and average $\nabla V$ and $\nabla^2 V$ at $m_t+L_t Z_i$. Note that this factorization is already needed for $\eps = 0$, so the per-time step computational cost does not change much with $\eps$.
We use a separate fixed batch of $4096$ draws to estimate KL by averaging the log density ratio. 

In these experiments, larger $\eps$ generally gives a faster initial decrease in KL per unit of flow time. This is consistent with Lemma~\ref{lem:inequality_gradient} applied to $\KL(\cdot | \pi)$: at the same Gaussian $(m,A)$, the covariance contribution to the KL dissipation is at least as large for $\eps>0$ as for $\eps=0$. However a comparison of the algorithmic complexity would also need to account for the step sizes required by the numerical integrator, we do not push the analysis that far here.

\subsection{The Gaussian-mixture case}
In~\eqref{eq:vi} we take $\mathcal{P}$ to be the family of mixtures of $K$ Gaussian measures. We follow the gradient flow of the same energy on the space of labeled mixture parameters, as in the Bures-Wasserstein setting~\cite{lambert2022variational,petit-talamon_variational_2025}. Write
\begin{equation*}
    \mu_\theta=\sum_{k=1}^K w_k \: \caln(m_k,A_k),\quad w_k>0,\quad \sum_{k=1}^K w_k=1,
\end{equation*}
where $m_k\in\R^d$ and $A_k\in\spd$ are the mean and covariance for the $k$th component, and $w_k$ is the corresponding mixture weight. Our parameter is the tuple $\theta=((m_k,A_k,w_k))_{k=1}^K$, and our energy is $\calf(\theta):=\KL(\mu_\theta|\pi)$. Using the same notation for a measure and its density, set $U_\theta=V+\log\mu_\theta$ and define
\begin{equation*}
    c_k=\E_{\caln(m_k,A_k)}[U_\theta],\qquad
    b_k=\E_{\caln(m_k,A_k)}[\nabla U_\theta],\qquad
    H_k=\E_{\caln(m_k,A_k)}[\nabla^2 U_\theta].
\end{equation*}
Since variations of the mixture have total mass zero, the first variation of the KL pairs the density variation with $U_\theta$. Gaussian integration by parts in each component then gives
\begin{equation}\label{eq:mixture_KL_differential}
    D\calf(\theta)[\dot\theta]
    = \int_{\R^d} U_\theta \, \diff \dot{\mu}_\theta 
    =\sum_{k=1}^K\left(c_k\dot w_k
    +w_k\ip{b_k}{\dot m_k}
    +\frac{w_k}{2}\ip{H_k}{\dot A_k}\right),
    \qquad \sum_{k=1}^K\dot w_k=0.
\end{equation}
To evaluate the derivatives of $U_\theta$, introduce the component responsibilities and scores 
\begin{equation*}
    r_k(x)=\frac{w_k\caln(m_k,A_k)(x)}{\mu_\theta(x)},\qquad
    s_k(x)=A_k^{-1}(m_k-x),\qquad
    s(x)=\sum_{k=1}^K r_k(x)s_k(x).
\end{equation*}
Then $\nabla\log\mu_\theta=s$ and
\[
  \nabla^2\log\mu_\theta=\sum_{k=1}^K r_k(s_ks_k^\top-A_k^{-1})-ss^\top.
\]

\paragraph{Fixed mixture weights.}
Fix $w_k=1/K$ for all $k$. We equip $(\R^d\times\spd)^K$ with the product metric in which each Gaussian factor carries weight $1/K$. For tangent vectors $\xi=(\xi_k)_{k=1}^K$ and $\eta=(\eta_k)_{k=1}^K$, with $\xi_k,\eta_k\in\R^d\times\sym$, the metric reads
\begin{equation*}
    G^\eps_\theta(\xi,\eta):=\frac1K\sum_{k=1}^K\bar g^\eps_{(m_k,A_k)}(\xi_k,\eta_k).
\end{equation*}
Below we write $A_k^\eps=(A_k^2+\eps^2 \id)^{1/2}$ and suppress the time dependence of the component parameters.

\begin{prop}
The gradient flow of $\calf$ on $((\R^d\times\spd)^K,G^\eps)$ is the system
\begin{equation}\label{eq:mixture_BS_flow}
    \begin{cases}
        \dot m_k &=-b_k,\\
        \dot A_k &=-L_{A_k^\eps}(H_k)=-A_k^\eps H_k-H_kA_k^\eps,
    \end{cases}
    \qquad k=1,\ldots,K.
\end{equation}
\end{prop}

\begin{proof}
With the weights fixed, the common factor $1/K$ in the differential~\eqref{eq:mixture_KL_differential} and the metric $G^\eps$ cancels. Comparing the mean and covariance pairings gives $\dot m_k=-b_k$ and $L_{A_k^\eps}^{-1}(\dot A_k)=-H_k$, respectively.
\end{proof}

For $K=1$, $\E_{\caln(m_1,A_1)}[s_1]=0$ and $\nabla_x^2\log\caln(m_1,A_1)(x)=-A_1^{-1}$, so \eqref{eq:mixture_BS_flow} reduces exactly to \eqref{eq:GF BS}. Taking $\eps=0$ instead recovers the componentwise Bures-Wasserstein flow. For $K>1$ the entropy term couples the dynamics of the different components through $\log\mu_\theta$.

\paragraph{Evolving mixture weights.}
Following the approach of \cite{lambert2022variational}, we now allow the weights to evolve in the open probability simplex $\Delta_K^\circ=\{w\in(0,\infty)^K:\sum_k w_k=1\}$. On $(\R^d\times\spd)^K\times\Delta_K^\circ$, we weight each Gaussian metric by $w_k$ and use the Fisher-Rao metric on the simplex. For $\gamma>0$, the resulting metric is
\begin{equation*}
    G^{\eps,\gamma}_\theta((\xi,u),(\eta,v))
    :=\sum_{k=1}^K\left[w_k\bar g^\eps_{(m_k,A_k)}(\xi_k,\eta_k)
    +\gamma\frac{u_k v_k}{w_k}\right],\qquad \sum_k u_k=\sum_k v_k=0.
\end{equation*}

\begin{prop}
The gradient flow of $\calf$ on $((\R^d\times\spd)^K\times\Delta_K^\circ,G^{\eps,\gamma})$ is the system
\begin{equation}\label{eq:mixture_weight_flow}
    \begin{cases}
        \dot m_k &=-b_k,\\
        \dot A_k &=-L_{A_k^\eps}(H_k),\\
        \dot w_k &=-\dfrac{w_k}{\gamma}(c_k-\bar c),
    \end{cases}
    \qquad k=1,\ldots,K,\qquad \bar c=\sum_{j=1}^K w_jc_j.
\end{equation}
\end{prop}

\begin{proof}
For each component, the factor $w_k$ in the differential and the metric cancels as in the fixed-weight case, giving the same mean and covariance equations. For any weight variation $u$ with $\sum_k u_k=0$, the weight equation must satisfy
\[
    \gamma\sum_k\frac{\dot w_k}{w_k}u_k=-\sum_k c_k u_k.
\]
Thus $\gamma\dot w_k/w_k+c_k$ is independent of $k$. Taking its $w_k$-weighted average and using $\sum_k\dot w_k=0$ identifies this constant as $\bar c$.
\end{proof}

As in~\eqref{eq:energy_dissipation}, the energy dissipates along any smooth solution $\theta_t$ with positive weights and positive definite covariances:
\begin{equation*}
    \frac{\diff}{\diff t}\calf(\theta_t)
    =-\sum_{k=1}^K w_k\left(\norm{b_k}^2
    +\frac12\ip{H_k}{L_{A_k^\eps}(H_k)}\right)
    -\frac1\gamma\sum_{k=1}^K w_k(c_k-\bar c)^2\leq0,
\end{equation*}
where the last term is omitted in the fixed-weight case. This identity alone does not imply convergence to a global minimizer: the Polyak-Łojasiewicz argument used for a single Gaussian does not directly extend to mixtures as it already fails for $\eps = 0$. 

\begin{figure}[tbp]
  \centering
  \providecommand{\mathdefault}[1]{#1}% Matplotlib PGF tick labels
  \resizebox{\linewidth}{!}{{\sffamily\sansmath\input{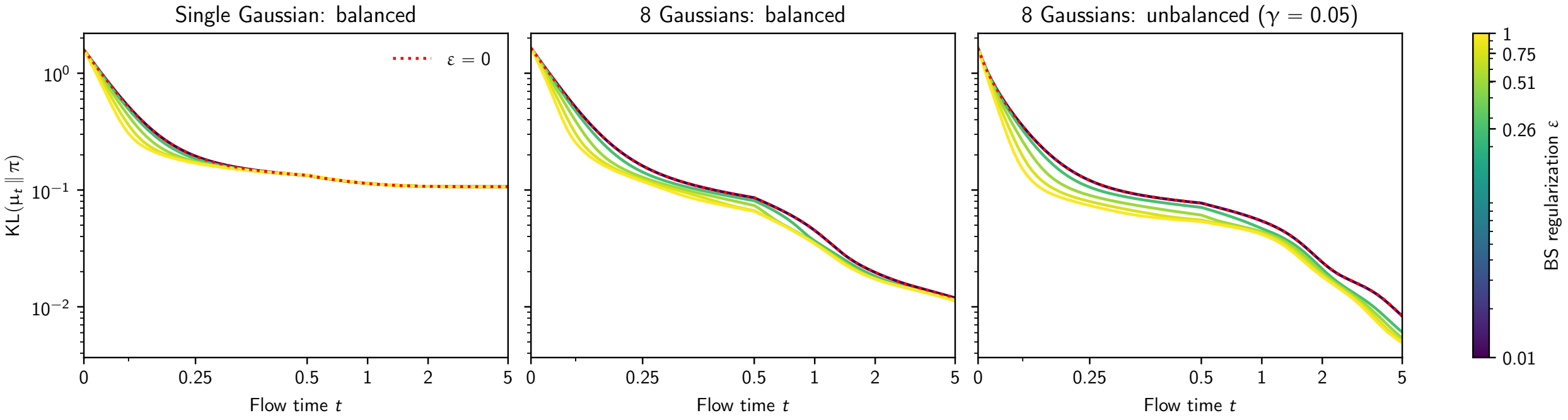}}}
  \caption{Gaussian mixture variational inference in 2D. Each panel shows KL versus flow time $t$; the time axis is linear up to $t=0.5$ and logarithmic thereafter. Left: approximation by gradient flow of a single Gaussian. Center: balanced gradient flow of 8 Gaussian components with fixed, uniform weights. Right: unbalanced flow with 8 Gaussian components and evolving weights ($\gamma=0.05$). Curves are colored by the value of $\eps$ from $0.01$ to $1$; the red dotted curve shows the Bures-Wasserstein flow $\eps=0$.}
  \label{fig:mixture-vi-flows}
\end{figure}

\paragraph{Numerical illustrations.}
Figure~\ref{fig:mixture-vi-flows} compares flows for the same 2D target $\pi$, a mixture of four Gaussians. We consider approximation via a single Gaussian and a mixture of $K=8$ Gaussians with both uniform and variable weights. The two Gaussian mixture approximations start from the same equally weighted mixture, whose mean and covariance match those of the initial single Gaussian. The center and right panels demonstrate the effect of allowing weights to vary via~\eqref{eq:mixture_weight_flow}. Similar to Figure~\ref{fig:gaussian-flow}, larger $\eps$ yields a faster initial decrease in KL. 

\paragraph{Acknowledgments}
Both LB and SZ visited HL at the Department of Decision Sciences and BIDSA research center of Bocconi University, whose hospitality is warmly acknowledged. SZ acknowledges support from the Simons Foundation. 

\paragraph{Use of generative AI}
During the research and preparation of this manuscript, the authors used AI models, specifically ChatGPT 6, for localized brainstorming on mathematical arguments, help with algebraic computations, polishing of the manuscript, and code writing. Among others the computations o, Example~\ref{ex:negative_curvature} and Proposition~\ref{prop:f_contraction_local} were suggested by ChatGPT 6 and checked by the authors; on the other hand the expansion of Theorem~\ref{thm:BS_metric} was derived by hand before AI tools were able to do it autonomously (though we do claim it adds scientific value to it). The manuscript was written by the authors, and they take full responsibility for the work.

\appendix

\section{Some results of matrix calculus}
\label{sec:matrix_calculus}

\paragraph{The Sylvester operator}
Recalling $L_A : M \mapsto AM + MA$ is the Sylvester operator. If $A \in \spd$ then $L_A$ is invertible, if $A$ is a diagonal matrix with diagonal coefficients $a_1, \ldots, a_d$ then  
\begin{equation}
\label{eq:LA_inverse_coeff}
L_A^{-1}(M) = \left( \frac{M_{ij}}{a_i + a_j} \right)_{i,j=1,\ldots, d}.
\end{equation}

\paragraph{The Daleckii–Krein formula}
If $f : I \subseteq \R \to \R$ is a function and $A \in \sym$ has its spectrum included in $I$, we define $f(A)$ as the symmetric matrix 
\begin{equation*}
f(A) = \sum_{i=1}^d f(\lambda_i) e_i  e_i^\top,
\end{equation*}
where $A = \sum_{i=1}^d \lambda_i e_i e_i^\top$ is the eigendecomposition of $A$ in an orthonormal basis $(e_i)_{i=1, \ldots d}$. If $f = \sqrt{\cdot}$ and $A \in \symp$ we recover as $f(A) =: A^{1/2}$ the unique matrix in $\symp$ whose square is $A$. 

\begin{prop}[{\cite[Thm.~5.3.1]{bhatia2009positive}}]
\label{prop:Daleckii–Krein}
Assume $f : I \subseteq \R \to \R$ is of class $C^1$. Then $f$, seen as a function from $\sym$ to $\sym$ is of class $C^1$ on its domain of definition.

Moreover, assume that $A \in \sym$ is diagonal with diagonal coefficients $(a_i)_{i=1, \ldots, d}$. The directional derivative of $f$ in the direction $M \in \sym$ is given as
\begin{equation*}
Df(A)[M] =  \left( \frac{f(a_i) - f(a_j)}{a_i - a_j} M_{ij} \right)_{i,j=1,\ldots d}, 
\end{equation*}
with the quotient understood as $f'(a_i)$ when $a_i=a_j$. In particular, 
\begin{equation*}
\tr(Df(A)[M]) = \langle f'(A), M \rangle. 
\end{equation*}
\end{prop}

\noindent When $f$ is the square-root, given~\eqref{eq:LA_inverse_coeff} it implies that the differential of $f$ at $A$ is $L_{A^{1/2}}^{-1}$. The latter can also be directly checked with the inverse function theorem, as $L_A$ is the differential of the square function.

\section{A classical result of measure theory}

We include the following lemma which combines two classical results of measure theory. 

\begin{lemma}
\label{lm:KL_compact_sublevel}
If $\pi$ is an absolutely continuous probability measure over $\R^d$, the sublevel sets of $(m,A) \mapsto \KL(\caln(m,A)|\pi)$ are compact in $\R^d \times \spd$.
\end{lemma}

\begin{proof}
It is well known that the sublevel set of $\mu \mapsto \KL(\mu|\pi)$ are compact with respect to the weak (a.k.a. narrow) convergence of measures, see e.g. \cite[Lem.~2.4(c)]{budhiraja2019analysis}. Moreover the set of Gaussian measure, as a set of all probability measures, is closed under weak convergence \cite[Ex~25.10]{Billingsley1995}. In addition, weak convergence of Gaussians measures implies convergence of their mean and covariance matrices. Having $\pi$ absolutely continuous shows that a covariance matrix in the sublevel set cannot be singular, meaning the sublevel set is included in $\R^d \times \spd$. 
\end{proof}

\section{Numerical setup}\label{app:numerics}
Each example uses one fixed target. Within each comparison we vary $\eps$ while keeping the target and initial distribution unchanged; the curves are not averages over target realizations. Code for replicating the figures is provided at \url{https://github.com/zsteve/bures_sinkhorn}. 

\begin{figure}
  \centering
  \resizebox{0.92\linewidth}{!}{{\sffamily\sansmath\input{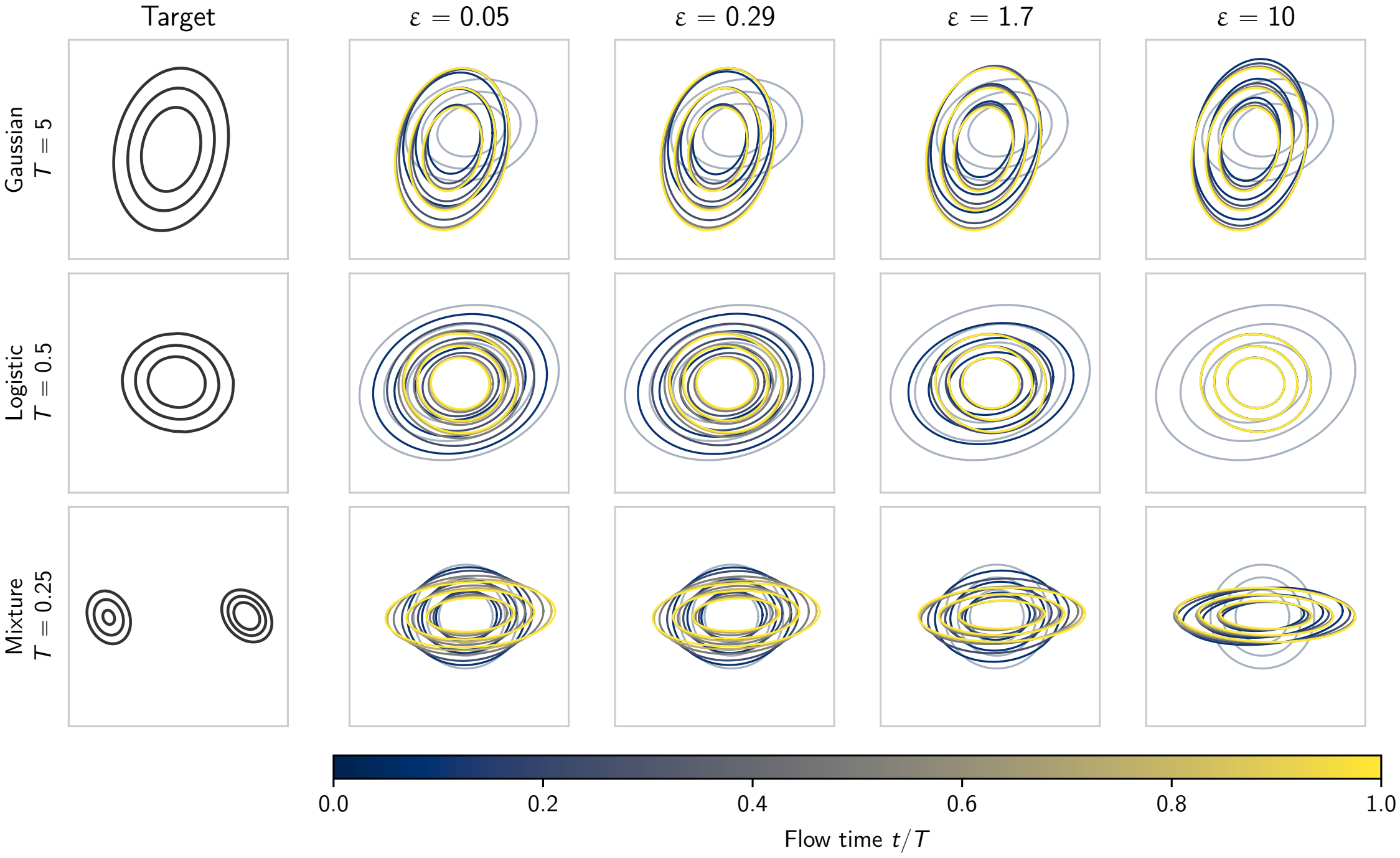}}}
  \caption{Gaussian VI trajectories from Figure~\ref{fig:gaussian-flow}. Left: target marginal. Remaining columns: flow trajectories for increasing $\eps$, overlaid at six times from initialization (dark blue) to the row's final time $T$ (yellow). Contours are at $20\%$, $40\%$, and $65\%$ of each marginal's peak density.}
  \label{fig:vi-contours}
\end{figure}

\paragraph{Gaussian VI (Figure~\ref{fig:gaussian-flow}).}
In dimension $d=10$ we integrate~\eqref{eq:GF BS} for ten logarithmically spaced values of $\eps$ from $0.05$ to $10$. We also include the Bures--Wasserstein reference ($\eps=0$). We use an adaptive Runge--Kutta solver and report $\KL(\mu_t|\pi)$ as a function of flow time $t$.

\emph{Gaussian target.} The target is a centered Gaussian with covariance $C$. The initial covariance $A_0$ does not commute with $C$, so the covariance flow does not decouple in a common eigenbasis. Starting at $m_0=\bm{1}/2$ (where $\bm{1} = (1, \ldots, 1)$), we use the exact mean trajectory, integrate the covariance to $t=5$, and evaluate the Gaussian KL in closed form.

\emph{Logistic posterior target.} We adapt the synthetic Bayesian logistic regression example of Lambert et al.~\cite[Appendix~I]{lambert2022variational}. The fixed data set contains 40 observations per class. We use no intercept and replace their flat prior with a standard Gaussian prior, so the negative log posterior has Hessian bounded below by $\id$. We retain the same initial covariance $A_0$ as for the Gaussian example and integrate to $t=0.5$.

\emph{Mixture target.} The target is a non-log-concave mixture of two Gaussians. The variational approximation is a single Gaussian initialized at the target mean with identity covariance. We evaluate KL over $0\le t\le0.25$.

Figure~\ref{fig:vi-contours} shows 2D marginals of the 10D flows. For the Gaussian and logistic targets we use the first two coordinates; for the mixture target we project both the target and the fitted Gaussians onto the first two principal components of the target covariance.

\begin{figure}
  \centering
  \resizebox{0.92\linewidth}{!}{{\sffamily\sansmath\input{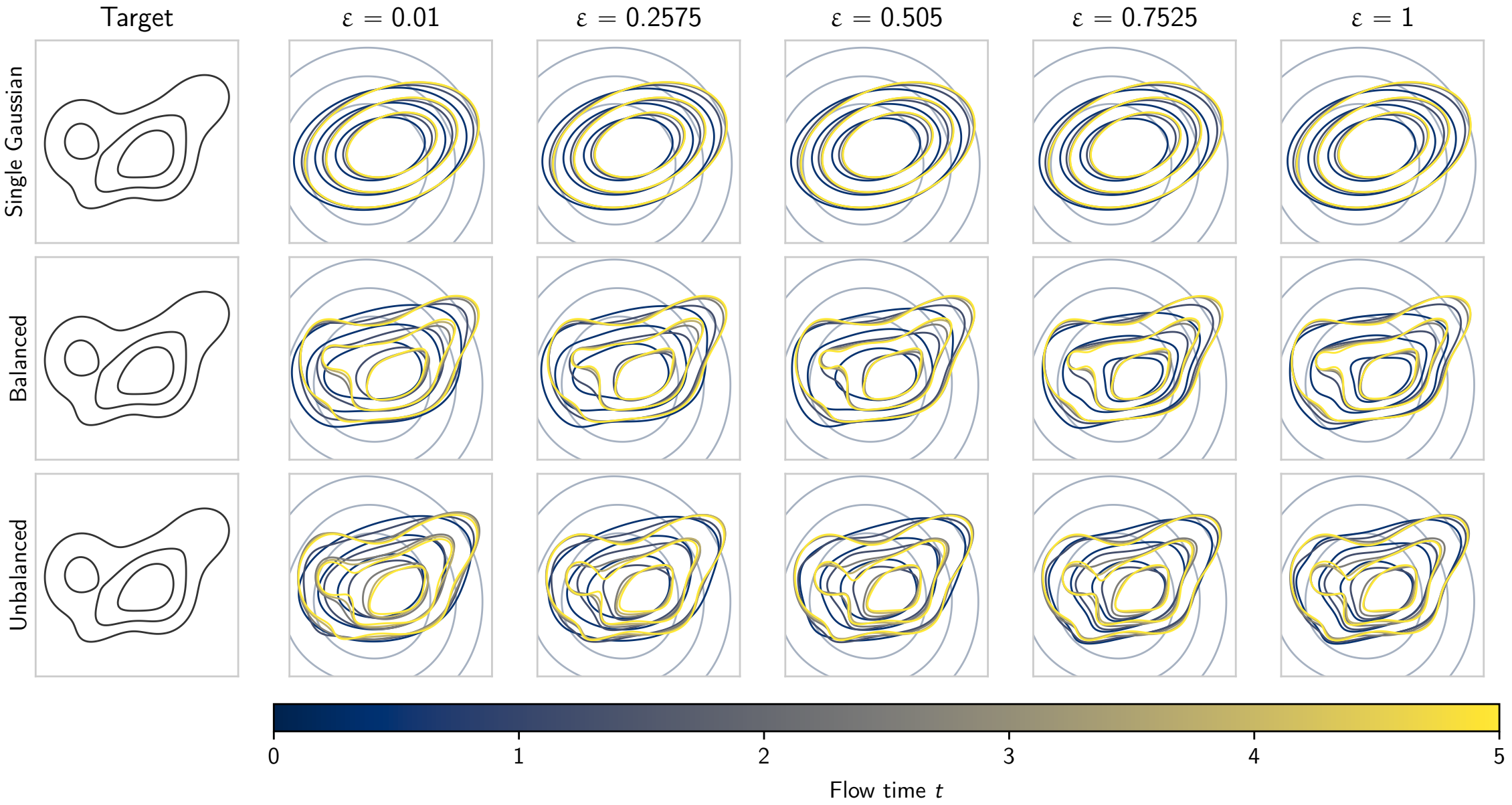}}}
  \caption{Gaussian mixture VI trajectories from Figure~\ref{fig:mixture-vi-flows}. Top: single Gaussian; middle: balanced 8-component mixture (fixed weights); bottom: unbalanced 8-component mixture (evolving weights). The left column shows the common four-component target. Each remaining panel overlays contours of the fitted density at $t=0,0.5,1.25,2.5,3.75,5$ (dark blue to yellow). Contours show $20\%$, $40\%$, and $65\%$ of the respective density maximum, on the same spatial axes throughout.}
  \label{fig:mixture-vi-contours}
\end{figure}

\paragraph{Gaussian mixture VI (Figure~\ref{fig:mixture-vi-flows}).}
The target is a fixed Gaussian mixture with 4 components in 2D. Balanced and unbalanced fits both start from the same uniformly weighted, 8-component mixture. The single-Gaussian baseline starts from $\caln(0,\id)$. The balanced flow integrates~\eqref{eq:mixture_BS_flow} with fixed weights, the unbalanced flow instead integrates~\eqref{eq:mixture_weight_flow} with $\gamma=0.05$. Here we use five linearly spaced values of $\eps$ from $0.01$ to $1$ and integrate over $0\le t\le5$. Figure~\ref{fig:mixture-vi-contours} compares the single-Gaussian fit with the two mixture fits.

\bibliographystyle{abbrv}
\bibliography{ref_BS}

\end{document}